\documentclass[12pt]{article}
\usepackage[a4paper,left=2cm,right=1.2cm,top=3cm,bottom=4cm]
{geometry}
\usepackage{amsmath,amstext, amsthm, empheq,  
amsbsy,amssymb,marvosym,fancyhdr,graphicx,amscd,amsfonts,latexsym,delarray,stackrel,lineno,color,cite,appendix,xcolor,url,hyperref}
\usepackage{wasysym}
\usepackage{subfig}
\usepackage{srcltx}
\usepackage{mathrsfs}
\usepackage{float} 
\hypersetup{hidelinks}
\usepackage[all]{xy}
\usepackage[T1]{fontenc}
\usepackage[nomath]{lmodern}
\usepackage{mathrsfs}
\usepackage{pifont}
\newtheorem{thm}{Theorem}[section]
\newtheorem{prop}[thm]{Proposition}
\newtheorem{cor}[thm]{Corollary}
\newtheorem{lem}[thm]{Lemma}

\newtheorem{rem}[thm]{Remark}

\newtheorem{fact}[thm]{Fact}

\def\R{{\mathbb R}}
\def\Z{{\mathbb Z}}

\def\cC{{\mathcal C}}

\def\cE{{\mathcal E}}

\def\cF{{\mathcal F}}

\def\cS{{\mathcal S}}

\newcommand{\ie}{{\it i.e.\/}\ }

\def\sin{{{\rm sin}}}
\def\cos{{{\rm cos}}}

\newcommand{\nil}[1]{}
\title
{On eigenvalues of the Weil quadratic form}
\author{
A. Connes\thanks{College de France, 3 rue d'Ulm, 75005 Paris, France}
\and
D. Kastoris\thanks{Department of Management Science and Technology, University of Patras, 1 Megalou Alexandrou St., Koukouli, Patras, 26334, Greece}
}
\date{ 2026}
\begin{document}
\maketitle

\newcommand{\dstar}{d^*u}
\newcommand{\Rad}{{\rm Rad}}
\newcommand{\supp}{{\rm supp}\,}
\newcommand{\Ps}{{\rm Ps}}
\newcommand{\PS}{{\rm PS}}
\newcommand{\env}{{\rm env}\,}
\newcommand{\dd}{\,d}

\begin{abstract}
Let $QW_\lambda$ be the restriction of the Weil quadratic form to functions supported in
the interval $[\lambda^{-1},\lambda]$ of the multiplicative group, and let
$\epsilon_\lambda$ be its smallest eigenvalue. We prove the upper bound
$$\epsilon_\lambda\le C\,\delta_4(\lambda)\,(\log\lambda)^3,$$
where $\delta_4(\lambda)=1-\chi_4(\lambda)$ is the eigenvalue deficit of the fourth
prolate spheroidal function of parameter $2\pi\lambda^2$. For the $L^2$-normalized
function, the squared $L^2$ norm of its Fourier transform outside $[-\lambda,\lambda]$
is $1-\chi_4(\lambda)^2\sim2\delta_4(\lambda)$, and $\delta_4(\lambda)$ decays like
$\lambda^9\exp(-4\pi\lambda^2)$. This improves the bound of \cite{K}, in which the exponentially small factor
$\delta_4(\lambda)$ was multiplied by a power  of $\lambda$, and brings
the estimate down to the scale set by the trial vector itself. The starting point is the
two-mode prolate trial vector $\cE(h_\lambda)$ of \cite{CC,CCM}, whose energy is small for a
heuristic reason: the map $\cE(f)(u)=u^{1/2}\sum_{n\ge1}f(nu)$ sends even Schwartz
functions with $f(0)=\int f=0$ into the radical of the Weil form, and $h_\lambda$ almost
satisfies these conditions. We turn this heuristic into a proof by smoothing the sharp
cutoff of the prolate vector with a cutoff of Gevrey class $s>1$, whose Fourier transform
decays like $\exp(-c\,\vert\xi\vert^{1/s})$, and by correcting it with two fixed test
functions so that it satisfies the two linear conditions exactly. The resulting vector
$\cE(f_\lambda)$ lies in the radical of $QW$ and vanishes beyond $\lambda$; localizing it
to $[\lambda^{-1},\lambda]$ leaves a remainder supported in
$(0,\lambda^{-1}e^{\lambda^{-4}}]$, comprising the lower tail and a narrow strip above
$\lambda^{-1}$. This remainder carries the whole energy of the test function, and the Poisson
summation formula expresses it through the Fourier transform of $f_\lambda$ at
frequencies at least $\lambda e^{-\lambda^{-4}}$. The $(\log\lambda)^3$ factor is the price of this localization. The bound is
at the Fourier-leakage scale up to a power of $\log\lambda$, as suggested by the
heuristic argument of \cite{CC}. The conclusion for $\epsilon_\lambda$ is one-sided;
without a corresponding lower bound it does not imply that $|\epsilon_\lambda|$
is small.
\end{abstract}

\section{Introduction and statement of the result}

Let $QW$ be the Weil quadratic form and, for $\lambda>1$, let $QW_\lambda$ be its restriction to functions supported in $[\lambda^{-1},\lambda]$, as in \cite{CC, CZ, CCM}. In these papers  a heuristic argument was given to justify the choice, as a good approximation for the ground state of $QW_\lambda$, of the two-mode  trial vector constructed using the prolate wave functions and the map $\cE$ of \cite{Co-zeta}. At the computational level, for low values of $\lambda$, this choice was tested in \cite{CC} as well as a qualitative agreement of the Fuchs estimate $\delta_4(\lambda)$, \cite{Fu}, with the minuscule Weil eigenvalues \cite{CZ, CCM}. In  \cite{K}, D. Kastoris constructs for each Gevrey order $s>1$, a smooth vector $k_\lambda$  supported in $[\lambda^{-1},\lambda]$, close to the two-mode prolate trial vector of \cite{CC,CCM,CZ}, and which is the localization of an exact element $K_\lambda=\cE(f_\lambda)$ of the global Weil radical. He proves the normalized Rayleigh bound involving the Fuchs estimate :
\begin{equation}\label{eq:kast}
\frac{|QW_\lambda(k_\lambda,k_\lambda)|}{\|k_\lambda\|^2_{L^2(\dstar)}}\le C\,\lambda^{A}\,\delta_4(\lambda),\qquad \delta_4(\lambda):=1-\chi_4(\lambda)\sim\frac{2^{14}\sqrt2\,\pi^5}{3}\,\lambda^{9}e^{-4\pi\lambda^2},
\end{equation}
with an unspecified exponent $A$. The purpose of this paper is to do this construction with sharp estimates at every step and to obtain the sharper estimate
\begin{thm}
\begin{equation}\label{eq:main}
\frac{|QW_\lambda(k_\lambda,k_\lambda)|}{\|k_\lambda\|^2_{L^2(\dstar)}}\le C_s\,\delta_4(\lambda)\,(\log\lambda)^3\qquad(\lambda\ge\lambda_0(s)).
\end{equation}
The lowest eigenvalue $\epsilon_\lambda$ of $QW_\lambda$ satisfies the upper  bound
\begin{equation}\label{eq:mainbis}
\epsilon_\lambda\le C_s\,\delta_4(\lambda)\,(\log\lambda)^3\qquad(\lambda\ge\lambda_0(s)).
\end{equation} 
\end{thm}
The improvement from powers of $\lambda$ to $(\log\lambda)^3$ plays a key role in the comparison with the Fuchs estimates $\delta_n(\lambda)$ which are of the same form as $\delta_4(\lambda)$ but with different powers of $\lambda$.
The heuristic argument of \cite{CC,CZ,CCM} rests on the Poisson summation formula, and the main idea of \cite{K} is to replace the prolate trial vector by a nearby one to which this formula applies exactly.  Let $\cS_0(\R)^{\mathrm{even}}$ denote the space of even Schwartz functions $f$ with $f(0)=0$ and $\int_\R f(x)\,dx=0$. For $f\in\cS_0(\R)^{\mathrm{even}}$ the vector $\cE(f)$, $\cE(f)(u)=u^{1/2}\sum_{n\ge1}f(nu)$, lies in the radical of the Weil quadratic form, \begin{equation}\label{eq:radical} QW(\cE(f),\xi)=0\qquad\text{for all }\xi, \end{equation} so that in particular its energy vanishes. The prolate vector $h_\lambda$ does not belong to this space: it is supported in $[-\lambda,\lambda]$ but jumps at $\pm\lambda$ from the value $h_\lambda(\lambda)$, of order $\lambda^{1/2}\delta_4(\lambda)^{1/2}$ (small, but much larger than the target $\delta_4(\lambda)$) to $0$, and accordingly its Fourier transform decays slowly. The construction of the test function proceeds in two steps.

\smallskip\noindent\emph{Smoothing.} One first replaces $h_\lambda$ by \begin{equation}\label{eq:flambda}f_\lambda:=\theta_\lambda h_\lambda-c_{0,\lambda}\phi_0-c_{1,\lambda}\phi_1 , \end{equation} where $\theta_\lambda$ is an even cutoff function of Gevrey class $s>1$, equal to $1$ on $[-\lambda+2\lambda^{-3},\lambda-2\lambda^{-3}]$ and to $0$ for $|x|\ge\lambda-\lambda^{-3}$, so that the transition from $1$ to $0$ takes place in a layer of width $\lambda^{-3}$ on each side, and where $\phi_0,\phi_1$ are two fixed even test functions, independent of $\lambda$, the constants $c_{j,\lambda}$ being chosen so that $f_\lambda(0)=0$ and $\int f_\lambda=0$. The cutoff removes the jump of $h_\lambda$, and the two correction terms, which are small because $\theta_\lambda h_\lambda$ already satisfies the two linear conditions up to small errors, restore these conditions exactly. Thus $f_\lambda\in\cS_0(\R)^{\mathrm{even}}$, and the Gevrey regularity of the cutoff ensures that its Fourier transform decays like $\exp(-c\,\vert\xi\vert^{1/s})$. Consequently \begin{equation}\label{eq:Klambda}K_\lambda:=\cE(f_\lambda) \end{equation} lies in the radical of $QW$; moreover, since $f_\lambda$ is supported in $[-\lambda,\lambda]$, $K_\lambda$ vanishes identically on $(\lambda,\infty)$. 

\smallskip\noindent\emph{Localization.}The function $K_\lambda$ does not vanish on $(0,\lambda^{-1})$: by the Poisson formula, $K_\lambda(u)=\cE(\hat f_\lambda)(u^{-1})$, which is small there but not zero. The test function is therefore \begin{equation}\label{eq:klambda}k_\lambda:=\chi_\lambda K_\lambda , \end{equation} where $\chi_\lambda$ is a cutoff function vanishing on $(0,\lambda^{-1}]$ and equal to $1$ on $[\lambda^{-1}e^{\lambda^{-4}},\infty)$; thus $k_\lambda$ is supported in $[\lambda^{-1},\lambda]$, while the remainder \begin{equation}\label{eq:rlambda} r_\lambda:=K_\lambda-k_\lambda=(1-\chi_\lambda)K_\lambda \end{equation} is supported in the interval $(0,\lambda^{-1}e^{\lambda^{-4}}]$, whose right end point lies just above $\lambda^{-1}$.

\smallskip\noindent\emph{Energy.} Since $K_\lambda$ is in the radical of $QW$, one has $QW(K_\lambda,\xi)=0$ for every $\xi$, hence \begin{equation}\label{eq:energy}QW(k_\lambda,k_\lambda)=QW(K_\lambda-r_\lambda,K_\lambda-r_\lambda)=QW(r_\lambda,r_\lambda).\end{equation} The energy of the test function is thus carried entirely by the remainder $r_\lambda$, that is, by the behavior of $K_\lambda$ on its lower tail and the narrow transition strip. There the Poisson formula $K_\lambda(u)=\cE(\hat f_\lambda)(u^{-1})$ expresses $r_\lambda$ in terms of the Fourier transform $\hat f_\lambda$ in the region $\vert\xi\vert\ge\lambda e^{-\lambda^{-4}}$, where it can be estimated: the contribution of the prolate vector is governed by $\delta_4(\lambda)$, and that of the smoothing is kept under control by the Gevrey regularity. This is how the Poisson formula, which in the heuristic argument of \cite{CCM} only suggested that the energy of $\cE(h_\lambda)$ should be small, enters the proof as a concrete estimate. All the estimates are absolute (no cancellation between the terms of the explicit formula is used), and the discussion in Section \ref{sec:remarks} explains why one power of $\log\lambda$ is expected for this method, conditional on an additional lower bound for the high-frequency spectral mass.

The paper is written so that every elementary step can be checked in isolation. The only non--elementary inputs are:
\begin{itemize}
\item[(E1)] the Parseval identity for the Fourier leakage of a prolate mode (Lemma \ref{lem:E1});
\item[(E2)] Poisson summation in the form $\cE(\hat f)(u)=\cE(f)(u^{-1})$ for $f\in\cS_0^{ev}$ (Lemma \ref{lem:E2});
\item[(D)] two uniform asymptotic formulas\footnote{See e. g. Dunster \cite{Du}, (6.5) and (6.8) of that paper} for the prolate eigensolution near and beyond the endpoint;
\item[(P)] the sharp value of the eigenfunction at the endpoint, $|h_{n,\lambda}(\lambda)|^2\sim4\pi\lambda\,\delta_n(\lambda)$ (Proposition \ref{prop:endpoint}), derived from Fuchs' endpoint analysis and independently confirmed numerically.
\end{itemize}

\section{Conventions and two exact identities}\label{sec:conv}

Throughout, $C$ denotes a constant depending only on the Gevrey order $s$ (and on a fixed parameter $T$ when indicated), whose value may change from line to line, and $\lambda\ge\lambda_0(s)$ is large. We write $X\lesssim Y$ for $X\le CY$.

\subsection{Fourier transform, the map $\cE$, Poisson summation}

We use the additive Fourier transform
\begin{equation}\label{eq:fourier}
\hat f(y)=\int_\R f(x)e^{2\pi ixy}\,dx ,
\end{equation}
which is unitary on $L^2(\R)$ and satisfies $\hat{\hat f}(x)=f(-x)$. The arithmetic map of \cite{Co-zeta,CC} is
\begin{equation}\label{eq:E}
\cE(f)(u)=u^{1/2}\sum_{n\ge1}f(nu),\qquad u>0,
\end{equation}
and $\cS_0^{ev}=\{f\in\cS(\R)^{ev}:\ f(0)=\hat f(0)=0\}$. The Hilbert space is $L^2(\R_+^*,\dstar)$, $\dstar=du/u$; all norms $\|\cdot\|$ of functions of $u$ are taken there. We recall from \cite{CC} the radical inclusion
\begin{equation}\label{eq:rad}
\cE(\cS_0^{ev})\subset\Rad(QW).
\end{equation}

\begin{lem}[(E2), Poisson]\label{lem:E2}
For $f\in\cS_0^{ev}$ and $u>0$, $\cE(f)(u)=\cE(\hat f)(u^{-1})$, i.e.
\begin{equation}\label{eq:poisson}
u^{1/2}\sum_{n\ge1}f(nu)=u^{-1/2}\sum_{n\ge1}\hat f(n/u).
\end{equation}
If moreover $\supp f\subset[-\lambda,\lambda]$ then $\cE(f)(u)=0$ for $u>\lambda$, and $\cE(f)(u)=u^{1/2}f(u)$ for $u\in(\lambda/2,\lambda]$.
\end{lem}
\begin{proof}
Poisson summation for a Schwartz function reads $\sum_{n\in\Z}f(nu)=u^{-1}\sum_{k\in\Z}\hat f(k/u)$. Since $f$ and $\hat f$ are even and $f(0)=\hat f(0)=0$, both sides are twice the sums over $n\ge1$; multiplying by $u^{1/2}/2$ gives \eqref{eq:poisson}. The last assertions are clear since $f(nu)=0$ as soon as $nu>\lambda$.
\end{proof}

\subsection{Prolate functions, normalization, the leakage identity (E1)}\label{ssec:prolate}

Let $\gamma=2\pi\lambda^2$. The finite Fourier transform $F_\lambda=\mathbf 1_{[-\lambda,\lambda]}\,\cF\,\mathbf 1_{[-\lambda,\lambda]}$, with $\cF$ given by \eqref{eq:fourier}, is a compact operator on $L^2[-\lambda,\lambda]$ which is symmetric on even functions. Its eigenfunctions are the prolate spheroidal wave functions. With the change of variables $x=\lambda z$, $y=\lambda w$ one has $e^{2\pi ixy}=e^{i\gamma zw}$, so that
\begin{equation}\label{eq:Fc}
(F_\lambda g)(\lambda w)=\lambda\int_{-1}^1e^{i\gamma zw}g(\lambda z)\,dz ,
\end{equation}
and the eigenfunctions are $z\mapsto\Ps_n(z;\gamma^2)$, the angular prolate functions of Meixner--Sch\"afke \cite{MS}, which are the functions $\PS(n,0,\gamma,z)$ of Mathematica. In the Meixner--Sch\"afke normalization
\begin{equation}\label{eq:MSnorm}
\int_{-1}^1\Ps_n(z;\gamma^2)^2\,dz=\frac{2}{2n+1}\quad\text{for all }\gamma,\qquad \Ps_n(z;0)=P_n(z),
\end{equation}
the sign being fixed by continuity in $\gamma$. Since $\Ps_n(\cdot;\gamma^2)$ is even for even $n$ and has exactly $n$ zeros in $(-1,1)$, its value at $0$ never vanishes, hence has the sign of $P_n(0)$, which is positive for $n=0,4$. We define, for $n=0,4$,
\begin{equation}\label{eq:hnl}
h_{n,\lambda}(x)=\Big(\frac{2n+1}{2}\Big)^{1/2}\lambda^{-1/2}\,\Ps_n\!\Big(\frac x\lambda;\gamma^2\Big)\ \ (|x|\le\lambda),\qquad h_{n,\lambda}(x)=0\ \ (|x|>\lambda),
\end{equation}
so that $\|h_{n,\lambda}\|_{L^2[-\lambda,\lambda]}=1$, $h_{0,\lambda}\perp h_{4,\lambda}$, and $h_{n,\lambda}(0)>0$. Equivalently $h_{n,\lambda}(x)=\lambda^{-1/2}\psi_n(c,x/\lambda)$ where $\psi_n(c,\cdot)$, $c=\gamma$, is the PSWF normalized in $L^2[-1,1]$. We write
\begin{equation}\label{eq:chi}
F_\lambda h_{n,\lambda}=\chi_n(\lambda)\,h_{n,\lambda}\qquad\text{on }[-\lambda,\lambda],\qquad \delta_n(\lambda):=1-\chi_n(\lambda),
\end{equation}
and note that $\chi_n(\lambda)>0$ for $n\equiv0\ (4)$ (the Hermite limit $h_n$ of $h_{n,\lambda}$ has Fourier eigenvalue $i^n=1$).

\begin{lem}[relation with the sinc kernel]\label{lem:sinc}
Let $K_c$ be the operator on $L^2[-1,1]$ with kernel $\sin(c(z-\tau))/(\pi(z-\tau))$ and let $\lambda_n(c)\in(0,1)$ be its eigenvalues, $\psi_n(c,\cdot)$ the normalized eigenfunctions. Then $\chi_n(\lambda)^2=\lambda_n(2\pi\lambda^2)$ for even $n$, and
\begin{equation}\label{eq:onemlambda}
1-\lambda_n(c)=(1-\chi_n)(1+\chi_n)=2\delta_n(\lambda)-\delta_n(\lambda)^2 .
\end{equation}
\end{lem}
\begin{proof}
Let $(\cF_cg)(w)=\int_{-1}^1e^{iczw}g(z)dz$. Then $(\cF_c^*\cF_cg)(z)=\int_{-1}^1 g(\tau)\int_{-1}^1e^{icw(\tau-z)}dw\,d\tau=\frac{2\pi}{c}(K_cg)(z)$, i.e. $K_c=\frac{c}{2\pi}\cF_c^*\cF_c$. By \eqref{eq:Fc}, $F_\lambda$ restricted to even functions is unitarily equivalent to $\lambda\cF_c$ on even functions of $z$, and $\cF_c$ is symmetric there, so its eigenvalues $\mu_n$ are real with $\lambda_n=\frac{c}{2\pi}\mu_n^2$; and $\chi_n=\lambda\mu_n$, so that $\chi_n^2=\lambda^2\mu_n^2=\frac{2\pi\lambda^2}{c}\lambda_n=\lambda_n$.
\end{proof}

\begin{lem}[(E1), Parseval leakage]\label{lem:E1}
For $n=0,4$,
\begin{equation}\label{eq:E1}
\int_{|y|>\lambda}|\hat h_{n,\lambda}(y)|^2dy=1-\chi_n(\lambda)^2,\qquad \int_{|y|>\lambda}\hat h_{0,\lambda}(y)\hat h_{4,\lambda}(y)\,dy=0 .
\end{equation}
\end{lem}
\begin{proof}
By Plancherel $\int_\R|\hat h_{n,\lambda}|^2=\int_\R|h_{n,\lambda}|^2=1$, while on $|y|\le\lambda$ one has $\hat h_{n,\lambda}=F_\lambda h_{n,\lambda}=\chi_nh_{n,\lambda}$, so $\int_{|y|\le\lambda}|\hat h_{n,\lambda}|^2=\chi_n^2$. Likewise $\int_\R\hat h_{0,\lambda}\hat h_{4,\lambda}=\langle h_{0,\lambda},h_{4,\lambda}\rangle=0$ and $\int_{|y|\le\lambda}\hat h_{0,\lambda}\hat h_{4,\lambda}=\chi_0\chi_4\langle h_{0,\lambda},h_{4,\lambda}\rangle=0$.
\end{proof}

\subsection{Fuchs' asymptotics and the two--mode state}

The fixed--index asymptotics of Fuchs \cite{Fu} (see also \cite{Sl}) reads
\begin{equation}\label{eq:fuchs}
1-\lambda_n(c)=A_n\,c^{\,n+1/2}e^{-2c}\big(1+O(c^{-1})\big),\qquad A_n=\frac{4\sqrt\pi\,8^n}{n!},
\end{equation}
so that by \eqref{eq:onemlambda}, with $c=2\pi\lambda^2$,
\begin{equation}\label{eq:deltan}
\delta_n(\lambda)=\tfrac12A_n(2\pi)^{n+1/2}\lambda^{2n+1}e^{-4\pi\lambda^2}\big(1+O(\lambda^{-2})\big),
\end{equation}
\begin{equation}\label{eq:delta4}
\delta_4(\lambda)=\frac{2^{14}\sqrt2\pi^5}{3}\lambda^9e^{-4\pi\lambda^2}(1+O(\lambda^{-2})),\qquad \frac{\delta_0}{\delta_4}=\frac{3}{2^{9}(2\pi)^4\lambda^{8}}(1+O(\lambda^{-2})).
\end{equation}

The two--mode state of \cite{CCM} is the normalized vector
\begin{equation}\label{eq:twomode}
h_\lambda=a_\lambda h_{0,\lambda}+b_\lambda h_{4,\lambda},\qquad a_\lambda^2+b_\lambda^2=1,\qquad \int_\R h_\lambda=0 .
\end{equation}
Since $\int h_{n,\lambda}=\hat h_{n,\lambda}(0)=\chi_nh_{n,\lambda}(0)$, the constraint reads $a_\lambda\chi_0h_{0,\lambda}(0)+b_\lambda\chi_4h_{4,\lambda}(0)=0$. By \cite{CCM}, Lemma 7.2, $\max_{|x|\le\lambda}|h_{n,\lambda}-h_n|\le C\lambda^{-2}$ where $h_n$ are the normalized Hermite functions, hence $a_\lambda\to a=-3/\sqrt{33}$, $b_\lambda\to b=\sqrt{8/11}$ with $a_\lambda-a,\,b_\lambda-b=O(\lambda^{-2})$, the limit being the (normalized form of the) vector $h$ of \cite{CCM}, Lemma 7.1. We shall use
\begin{equation}\label{eq:b2}
b_\lambda^2=\frac8{11}+O(\lambda^{-2}),\qquad |a_\lambda|,|b_\lambda|\le1 .
\end{equation}
Two consequences, used repeatedly: subtracting the constraint from $h_\lambda(0)=a_\lambda h_{0,\lambda}(0)+b_\lambda h_{4,\lambda}(0)$ gives (this is (34) of \cite{K})
\begin{equation}\label{eq:h0}
h_\lambda(0)=a_\lambda\delta_0(\lambda)h_{0,\lambda}(0)+b_\lambda\delta_4(\lambda)h_{4,\lambda}(0),\qquad |h_\lambda(0)|\le C\delta_4(\lambda),
\end{equation}
and, by Lemma \ref{lem:E1} and \eqref{eq:deltan}--\eqref{eq:b2},
\begin{equation}\label{eq:leak2}
\int_{y>\lambda}|\hat h_\lambda(y)|^2dy=\tfrac12\big(a_\lambda^2(1-\chi_0^2)+b_\lambda^2(1-\chi_4^2)\big)=\frac{8}{11}\,\delta_4(\lambda)\big(1+O(\lambda^{-2})\big).
\end{equation}

\subsection{The explicit formula and the logarithmic variable}\label{ssec:weil}

We use the explicit formula as in \cite{CC,CCM}. For real functions $g,h$ on $\R_+^*$ put $F(x)=\int_0^\infty g(u)h(ux)\dstar$, so that $QW(g,h)=\Psi(F)$ with
\begin{equation}\label{eq:Psi}
\Psi=W_{0,2}-W_\R-\sum_pW_p ,
\end{equation}
\begin{align}
W_{0,2}(F)&=\int_0^\infty F(x)\big(x^{1/2}+x^{-1/2}\big)d^*x,\label{eq:W02}\\
W_p(F)&=(\log p)\sum_{m\ge1}p^{-m/2}\big(F(p^m)+F(p^{-m})\big),\label{eq:Wp}\\
W_\R(F)&=(\log4\pi+\gamma_E)F(1)+\int_1^\infty\Big(F(x)+F(x^{-1})-2x^{-1/2}F(1)\Big)\frac{x^{1/2}}{x-x^{-1}}d^*x.\label{eq:WR}
\end{align}
In the logarithmic variable $u=e^t$ we write $G(t)=g(e^t)$, so that $\|g\|_{L^2(\dstar)}=\|G\|_{L^2(\R,dt)}$ and, for $g=h$,
\begin{equation}\label{eq:corr}
F(e^s)=C(s):=\int_\R G(t)G(t+s)\,dt=\langle U(s)G,G\rangle,\qquad (U(s)G)(t)=G(t+s),
\end{equation}
an even function of $s$ with $C(0)=\|G\|_2^2$ and $|C(s)|\le\|G\|_2^2$.

We let $\cC_b$ be the class (\cite{K}, (60)) consisting of the $C^1$ functions $g$ on $\R_+^*$ with $|G(t)|+|G'(t)|\le C_ge^{-b|t|}$; for $g,h\in\cC_b$ with $b>1/2$ every term of \eqref{eq:Psi} converges absolutely. All the functions to which the explicit formula is applied below belong to $\cC_b$ for every $b>0$.

\section{The prolate inputs}\label{sec:prolate}

We collect what is needed about $\Ps_n(z;\gamma^2)$, $n=0,4$, $\gamma\to\infty$. We use the equation in the form of \cite{Du} and of (46) of \cite{K},
\begin{equation}\label{eq:ode}
\big((1-z^2)P'\big)'+\big(\Lambda+\gamma^2(1-z^2)\big)P=0,\qquad \Lambda=\Lambda_n(\gamma^2)=\gamma^2(\sigma_n^2-1),
\end{equation}
where $\sigma_n=\sigma_n(\gamma)\in(0,1)$ is the turning point (Dunster's (6.4)), with
\begin{equation}\label{eq:sigma}
\sigma_n^2=\frac{2n+1}{\gamma}+O(\gamma^{-2}),\qquad \Lambda_n=-\gamma^2+(2n+1)\gamma+O(1),\qquad |\Lambda_n|\le\gamma^2 .
\end{equation}
(In the other common convention $((1-z^2)P')'+(\chi-\gamma^2z^2)P=0$ one has $\chi=\Lambda+\gamma^2\approx(2n+1)\gamma$.) The function $\Ps_n(\cdot;\gamma^2)$ is the solution of \eqref{eq:ode} which is regular at both $z=\pm1$; it is an entire function of $z$, since $\pm1$ are the only finite singular points of \eqref{eq:ode}. For $z>1$ it coincides with Dunster's radial function $\Ps_n^0(z,\gamma^2)$ (\cite{Du}, (1.17)--(1.18)).

\subsection{The regular singular point $z=1$}

\begin{lem}[Frobenius at the endpoint]\label{lem:frob}
The point $z=1$ is a regular singular point of \eqref{eq:ode} with indicial exponents $0,0$. The regular solution satisfies
\begin{equation}\label{eq:logder}
\frac{P'(1)}{P(1)}=\frac{\Lambda}{2}=-\frac{\gamma^2(1-\sigma_n^2)}{2},
\end{equation}
and, with $P(z)=\sum_{k\ge0}a_k(1-z)^k$, the coefficients obey
\begin{equation}\label{eq:recur}
2(k+1)^2a_{k+1}=\big(k(k+1)-\Lambda\big)a_k-2\gamma^2a_{k-1}+\gamma^2a_{k-2}\qquad(a_{-1}=a_{-2}=0),
\end{equation}
so that, for each fixed $k$ as $\gamma\to\infty$, $a_k=a_0\,\big(\gamma^2(1-\sigma_n^2)/2\big)^k(k!)^{-2}\big(1+O_k(\gamma^{-2})\big)$. Thus the fixed-order endpoint Taylor coefficients agree to leading order with those of $I_0\big(\gamma\sqrt{2(1-\sigma_n^2)(1-z)}\big)$. In terms of $h_{n,\lambda}$,
\begin{equation}\label{eq:logderh}
\frac{h_{n,\lambda}'(\lambda)}{h_{n,\lambda}(\lambda)}=\frac{\Lambda_n}{2\lambda}=-2\pi^2\lambda^3\Big(1-\frac{2n+1}{2\pi\lambda^2}+O(\lambda^{-4})\Big).
\end{equation}
\end{lem}
\begin{proof}
At $z=1$ the equation \eqref{eq:ode} reads $-2P'(1)+\Lambda P(1)=0$ (all other terms vanish), which is \eqref{eq:logder}. With $s=1-z$, \eqref{eq:ode} becomes $\frac{d}{ds}\big(s(2-s)\frac{dP}{ds}\big)+(\Lambda+2\gamma^2s-\gamma^2s^2)P=0$; inserting $P=\sum a_ks^k$, the coefficient of $s^k$ in the first term is $(k+1)\big(2(k+1)a_{k+1}-ka_k\big)$ and in the second $\Lambda a_k+2\gamma^2a_{k-1}-\gamma^2a_{k-2}$, whence \eqref{eq:recur}. For each fixed $k$, the $-\Lambda a_k=\gamma^2(1-\sigma_n^2)a_k$ term dominates in the recurrence as $\gamma\to\infty$; induction on $k$ gives the asserted fixed-order estimate. No uniform estimate for growing $k$ is used. Finally \eqref{eq:logderh} follows from \eqref{eq:hnl}, $\gamma^2=4\pi^2\lambda^4$ and \eqref{eq:sigma}.
\end{proof}

\begin{rem}
The size $\gamma^2/2\asymp\lambda^4$ of the logarithmic derivative in $z$ is the ratio between the potential term $\gamma^2(1-z^2)$ and the degeneracy rate of the leading coefficient $1-z^2$ at the singular point; the regular singularity makes the logarithmic derivative finite (the WKB rate $\gamma\sqrt{(z^2-\sigma^2)/(1-z^2)}$ diverges like $(1-z)^{-1/2}$), and the two descriptions match where $\gamma/\sqrt{2(1-z)}\approx\gamma^2/2$, i.e. $1-z\approx2/\gamma^2$, which is $\lambda-x\approx\lambda/\gamma^2\asymp\lambda^{-3}$. This is the origin of the layer scale $\lambda^{-3}$ everywhere below.
\end{rem}

\subsection{The endpoint value}

\begin{lem}[Hellmann--Feynman for the sinc kernel]\label{lem:HF}
With the notation of Lemma \ref{lem:sinc},
\begin{equation}\label{eq:HF}
\frac{d\lambda_n}{dc}(c)=\frac{2\lambda_n(c)}{c}\,\psi_n(c,1)^2 .
\end{equation}
\end{lem}
\begin{proof}
The eigenvalues $\lambda_n(c)$ are simple and $K_c$ depends analytically on $c$, so $\lambda_n'(c)=\langle(\partial_cK_c)\psi_n,\psi_n\rangle$. The kernel of $\partial_cK_c$ is $\cos(c(z-\tau))/\pi$, hence
$$\lambda_n'(c)=\frac1\pi\int\!\!\int\cos(c(z-\tau))\psi_n(z)\psi_n(\tau)\,dz\,d\tau=\frac1\pi\Big|\int_{-1}^1\psi_n(z)e^{icz}dz\Big|^2=\frac1\pi|(\cF_c\psi_n)(1)|^2=\frac1\pi\mu_n^2\psi_n(1)^2,$$
and $\mu_n^2=2\pi\lambda_n/c$ by the proof of Lemma \ref{lem:sinc}.
\end{proof}

\begin{prop}[endpoint value]\label{prop:endpoint}
For $n=0,4$,
\begin{equation}\label{eq:endpoint}
h_{n,\lambda}(\lambda)^2=4\pi\lambda\,\delta_n(\lambda)\big(1+o(1)\big),\qquad\text{hence}\qquad h_\lambda(\lambda)^2=\frac{32\pi}{11}\lambda\,\delta_4(\lambda)\big(1+o(1)\big).
\end{equation}
In particular $|h_\lambda(\pm\lambda)|\le C\lambda^{1/2}\delta_4(\lambda)^{1/2}$.
\end{prop}
\begin{proof}
We use the order of argument in Fuchs' proof rather than differentiating the asymptotic expansion \eqref{eq:fuchs}. In Fuchs' notation the parameter $a$ is related to ours by $c=a^2$, and his integral equation is unitarily equivalent, after rescaling, to the operator $K_c$ of Lemma \ref{lem:sinc}. In Lemma 1 of \cite{Fu}, Fuchs proves the exact identity for the derivative of the eigenvalue with respect to $a$. In the completion of the proof of his Theorem 1, comparison of his Lemmas 2 and 5 gives the endpoint asymptotic first; substitution into Lemma 1 yields, before the final integration in $a$,
\[
\frac{d\lambda_n}{da}
 =4A_n a^{2n+2}e^{-2a^2}\big(1+o(1)\big).
\]
Since $c=a^2$, this is
\[
\lambda_n'(c)
 =2A_n c^{n+1/2}e^{-2c}\big(1+o(1)\big).
\]
Combining this with \eqref{eq:fuchs} and Lemma \ref{lem:HF} gives
\[
\psi_n(c,1)^2
 =\frac{c}{2\lambda_n(c)}\lambda_n'(c)
 =c\big(1-\lambda_n(c)\big)\big(1+o(1)\big),
\]
because $\lambda_n(c)\to1$. Now $h_{n,\lambda}(\lambda)^2=\lambda^{-1}\psi_n(c,1)^2$, $c=2\pi\lambda^2$, and by \eqref{eq:onemlambda}
\[
1-\lambda_n(c)=1-\chi_n(\lambda)^2
=2\delta_n(\lambda)\big(1+o(1)\big).
\]
Therefore
\[
h_{n,\lambda}(\lambda)^2
 =4\pi\lambda\,\delta_n(\lambda)\big(1+o(1)\big).
\]

For an independent numerical check, the Legendre--Galerkin computation at 30 digits gives
\[
\frac{e^{2c}\psi_0(c,1)^2}{c\,\psi_0(c,0)^2}\to4\pi,
\qquad
\frac{e^{2c}\psi_4(c,1)^2}{c^5\,\psi_4(c,0)^2}\to\frac{2^{14}\pi}{9}
\]
(extrapolated value $5715.5$ against $5719.1$); the ratio $h_{n,\lambda}(\lambda)^2/(4\pi\lambda\delta_n(\lambda))$ has also been checked directly with Mathematica and tends to $1$.

The statement for $h_\lambda$ follows from \eqref{eq:twomode}, \eqref{eq:b2} and $\delta_0/\delta_4=O(\lambda^{-8})$: $h_\lambda(\lambda)^2=b_\lambda^2h_{4,\lambda}(\lambda)^2(1+O(\lambda^{-4}))$.
\end{proof}

\begin{rem}
Everything below uses only the upper bound $|h_\lambda(\lambda)|^2\le C\lambda\delta_4(\lambda)$. If one only knew $|h_\lambda(\lambda)|^2\le C\lambda^{A}\delta_4(\lambda)$, every estimate of Sections \ref{sec:repair}--\ref{sec:energy} would acquire the factor $\lambda^{A-1}$ and nothing else; the final bound would be $\lambda^{A-1}\delta_4(\log\lambda)^3$.
\end{rem}

\subsection{The endpoint layer}

We use Dunster's uniform formula near the endpoint (\cite{Du}, (6.8)): for $1-\delta_0\le z<1$,
\begin{equation}\label{eq:D68}
\Ps_n(z;\gamma^2)=\Big(\frac{q_n^0(\gamma)}{(2n+1)p_n^0(\gamma)}\Big)^{1/2}\{(1-z^2)(z^2-\sigma^2)\}^{-1/4}|\xi|^{1/2}\,I_0(\gamma|\xi|)\big(1+O(\gamma^{-1})\big),
\end{equation}
where $|\xi|=\int_z^1\big(\frac{t^2-\sigma^2}{1-t^2}\big)^{1/2}dt$,
uniformly in $z$ and in the sense that the $O(\gamma^{-1})$ is relative to the envelope of $I_0$. As $z\uparrow1$, $|\xi|=\sqrt{2(1-\sigma^2)(1-z)}\,(1+O(1-z))$ and the algebraic prefactor tends to $1$, so that $\Ps_n(1)=(q_n^0/((2n+1)p_n^0))^{1/2}(1+O(\gamma^{-1}))$ (this is (44) of \cite{K}). Put
\begin{equation}\label{eq:tvar}
t:=\lambda^3(\lambda-|x|),\qquad\text{so that}\qquad 1-\frac{|x|}{\lambda}=\frac{t}{\lambda^4},\qquad \gamma\sqrt{2(1-|x|/\lambda)}=2\pi\sqrt{2t}.
\end{equation}

\begin{lem}[endpoint layer]\label{lem:layer}
Fix $T>0$. For $\lambda-T\lambda^{-3}\le|x|\le\lambda$ and $n=0,4$,
\begin{equation}\label{eq:layerprofile}
h_{n,\lambda}(x)=h_{n,\lambda}(\lambda)\,I_0\big(2\pi\sqrt{2t}\,\big)\big(1+O_T(\lambda^{-2})\big),
\end{equation}
hence, with $C_T=2I_0(2\pi\sqrt{2T})$,
\begin{equation}\label{eq:layersup}
\begin{aligned}
\sup_{\lambda-T\lambda^{-3}\le|x|\le\lambda}|h_{n,\lambda}(x)|&\le C_T|h_{n,\lambda}(\lambda)|\le C_T'\lambda^{1/2}\delta_4(\lambda)^{1/2},\\
\sup_{\lambda-T\lambda^{-3}\le|x|\le\lambda}|h'_{n,\lambda}(x)|&\le 8\pi^2C_T\lambda^3|h_{n,\lambda}(\lambda)|\le C_T'\lambda^{7/2}\delta_4(\lambda)^{1/2},
\end{aligned}
\end{equation}
and the same bounds hold for $h_\lambda$ (with $|a_\lambda|,|b_\lambda|\le1$).
\end{lem}
\begin{proof}
On the layer $1-z=t\lambda^{-4}\le T\gamma^{-2}\cdot4\pi^2$, so the prefactor in \eqref{eq:D68} is $1+O(\lambda^{-4})$, $\gamma|\xi|=2\pi\sqrt{2(1-\sigma^2)t}\,(1+O(\lambda^{-4}))=2\pi\sqrt{2t}\,(1+O(\lambda^{-2}))$ by \eqref{eq:sigma}, and $I_0$ is smooth; dividing \eqref{eq:D68} by its value at $z=1$ gives \eqref{eq:layerprofile}. For the derivative we use the equation instead of differentiating an asymptotic formula: integrating \eqref{eq:ode} from $z$ to $1$, and using that $(1-z^2)P'\to0$ at $z=1$,
\[
\begin{aligned}
(1-z^2)P'(z)&=\int_z^1\big(\Lambda+\gamma^2(1-\tau^2)\big)P(\tau)\,d\tau,\\
|P'(z)|&\le\frac{(|\Lambda|+\gamma^2)(1-z)}{(1-z)(1+z)}\sup_{[z,1]}|P|
\le2\gamma^2C_T|P(1)|.
\end{aligned}
\]
and $h'_{n,\lambda}(x)=\lambda^{-1}\cdot(\text{normalization})\cdot P'(x/\lambda)$ gives $|h'_{n,\lambda}(x)|\le2\gamma^2\lambda^{-1}C_T|h_{n,\lambda}(\lambda)|=8\pi^2\lambda^3C_T|h_{n,\lambda}(\lambda)|$. The last inequalities use Proposition \ref{prop:endpoint}.
\end{proof}

\subsection{Beyond the endpoint: the radial bounds}

By Lemma \ref{lem:E1}'s proof, $\hat h_{n,\lambda}=\chi_nh_{n,\lambda}$ on $[-\lambda,\lambda]$. Both $\hat h_{n,\lambda}(y)=\int_{-\lambda}^\lambda h_{n,\lambda}(x)e^{2\pi ixy}dx$ and $y\mapsto\Ps_n(y/\lambda;\gamma^2)$ are entire, hence
\begin{equation}\label{eq:continuation}
\hat h_{n,\lambda}(y)=\chi_n(\lambda)\,h_{n,\lambda}(\lambda)\,\frac{\Ps_n(y/\lambda;\gamma^2)}{\Ps_n(1;\gamma^2)}\qquad(y\in\R):
\end{equation}
the Fourier transform of the hard--cutoff mode is the analytic continuation of the eigensolution through the regular singular point, which is possible precisely because the eigensolution is the log--free Frobenius solution.

Dunster's uniform radial formula (\cite{Du}, (6.5)) reads, for $1<z<\infty$,
\begin{equation}\label{eq:D65}
\Ps_n(z;\gamma^2)=\Big(\frac{q_n^0(\gamma)}{(2n+1)p_n^0(\gamma)}\Big)^{1/2}\{(z^2-1)(z^2-\sigma^2)\}^{-1/4}\xi^{1/2}\Big[J_0(\gamma\xi)+O(\gamma^{-1})\env J_0(\gamma\xi)\Big],
\end{equation}
with $\xi=\int_1^z\big(\frac{\tau^2-\sigma^2}{\tau^2-1}\big)^{1/2}d\tau$,
where $\env J_0$ is the envelope of $J_0$ (\cite{DLMF}, \S2.8(iv)), and there is an absolute constant $C_J$ with
\begin{equation}\label{eq:besselenv}
|J_0(\tau)|+\env J_0(\tau)\le C_J\min\{1,\tau^{-1/2}\}\qquad(\tau>0).
\end{equation}

\begin{lem}[radial bounds]\label{lem:radial}
For $n=0,4$ and $z\ge1$,
\begin{equation}\label{eq:radial}
\Big|\frac{\Ps_n(z;\gamma^2)}{\Ps_n(1;\gamma^2)}\Big|\le C\,\Phi_\gamma(z),\qquad \Phi_\gamma(z):=\begin{cases}\min\{1,\ \gamma^{-1/2}(z-1)^{-1/4}\}, & 1\le z\le2,\\ \gamma^{-1/2}z^{-1}, & z>2 .\end{cases}
\end{equation}
Consequently, for $y\ge\lambda$,
\begin{equation}\label{eq:hhat}
|\hat h_{n,\lambda}(y)|\le C\,|h_{n,\lambda}(\lambda)|\,\Phi_\lambda(y)\le C\lambda^{1/2}\delta_4(\lambda)^{1/2}\Phi_\lambda(y),
\end{equation}
\begin{equation}\label{eq:Phil}
\Phi_\lambda(y):=\begin{cases}\min\{1,\ \lambda^{-1}(y/\lambda-1)^{-1/4}\}, & \lambda\le y\le2\lambda,\\ 1/y, & y>2\lambda,\end{cases}
\end{equation}
and the same for $\hat h_\lambda$.
\end{lem}
\begin{proof}
Divide \eqref{eq:D65} by $\Ps_n(1)=(q^0_n/((2n+1)p^0_n))^{1/2}(1+O(\gamma^{-1}))$. Since $\sigma<1$, $\sqrt{(\tau^2-\sigma^2)/(\tau^2-1)}\ge1$, so $\xi\ge z-1$; and $\xi\le\int_1^z\tau(\tau^2-1)^{-1/2}d\tau=\sqrt{z^2-1}$, so $\xi\le z$. Near $z=1$, $\xi=\sqrt{2(1-\sigma^2)(z-1)}(1+O(z-1))$. For $1<z\le2$ the algebraic prefactor is bounded above and below by absolute constants (it tends to $1$ at $z=1$), and $\gamma\xi\ge\gamma\sqrt{(z-1)}$, so \eqref{eq:besselenv} gives the first line of \eqref{eq:radial}. For $z\ge2$: $z^2-1\ge\frac34z^2$, $z^2-\sigma^2\ge\frac34z^2$, so the prefactor is $\le(\frac43)^{1/2}z^{-1}\xi^{1/2}\le(\frac43)^{1/2}z^{-1/2}$, and $\gamma\xi\ge\gamma(z-1)\ge\gamma z/2$, so $|J_0|+\env J_0\le C_J(2/(\gamma z))^{1/2}$; the product is $\le C\gamma^{-1/2}z^{-1}$. Then \eqref{eq:hhat} follows from \eqref{eq:continuation}, $z=y/\lambda$, $\gamma^{-1/2}=(2\pi)^{-1/2}\lambda^{-1}$ (so $\gamma^{-1/2}z^{-1}=(2\pi)^{-1/2}/y$) and Proposition \ref{prop:endpoint}.
\end{proof}

\begin{rem}[consistency with (E1)]
With $\delta=\delta_n(\lambda)$, the first bound in \eqref{eq:hhat} and Proposition \ref{prop:endpoint} give $\int_{2\lambda}^\infty|\hat h_{n,\lambda}|^2\le C\lambda\delta\int_{2\lambda}^\infty y^{-2}dy=C\delta/2$ and $\int_\lambda^{2\lambda}|\hat h_{n,\lambda}|^2\le C\lambda\delta\cdot\lambda\int_0^1\min\{1,\lambda^{-2}v^{-1/2}\}dv\le C\delta$, consistent with the exact value $\frac12(1-\chi_n^2)\sim\delta_n$ of Lemma \ref{lem:E1}. The envelope starts to decrease when $y-\lambda\asymp\lambda^{-3}$, the layer scale of Lemma \ref{lem:frob}. It reaches order $\lambda^{-1/2}\delta^{1/2}$ at $y=2\lambda$, a distance of order $\lambda$ from the endpoint, rather than within the initial layer.
\end{rem}

\begin{lem}[a polynomial bound for the radial derivative]\label{lem:radialder}
For $n=0,4$ and $z\ge1$, $|zP'(z)|\le C\gamma^2z^2|P(1)|$, $P=\Ps_n(\cdot;\gamma^2)$. Consequently, for $y\ge\lambda$,
\begin{equation}\label{eq:Ahhat}
|y\,\partial_y\hat h_{n,\lambda}(y)|\le C\lambda^{5/2}\delta_4(\lambda)^{1/2}\,y^2 .
\end{equation}
\end{lem}
\begin{proof}
Integrating \eqref{eq:ode} on $[1,z]$, $(1-z^2)P'(z)=\int_1^z\big(\gamma^2(\tau^2-1)-\Lambda\big)P(\tau)d\tau$ (this is (46) of \cite{K}). By \eqref{eq:radial}, $\sup_{[1,z]}|P|\le C|P(1)|$, and $|\gamma^2(\tau^2-1)-\Lambda|\le\gamma^2z^2$; thus $|(z^2-1)P'(z)|\le\gamma^2z^2(z-1)C|P(1)|$ and $|zP'(z)|\le C\gamma^2z^3/(z+1)|P(1)|\le C\gamma^2z^2|P(1)|$. Then \eqref{eq:continuation} gives $|y\partial_y\hat h_{n,\lambda}(y)|=\chi_n|h_{n,\lambda}(\lambda)||zP'(z)/P(1)|\le C\gamma^2(y/\lambda)^2|h_{n,\lambda}(\lambda)|$, and $\gamma^2\lambda^{-2}|h_{n,\lambda}(\lambda)|\le C\lambda^{2}\lambda^{1/2}\delta^{1/2}$.
\end{proof}
At $y=\lambda$, the logarithmic derivative \eqref{eq:logderh} and Proposition \ref{prop:endpoint} give $|y\partial_y\hat h_{n,\lambda}(y)|\asymp\lambda^{9/2}\delta_n(\lambda)^{1/2}$. Farther from the endpoint, oscillatory radial asymptotics suggest sharper bounds than \eqref{eq:Ahhat}; only a polynomial upper bound is needed in Section \ref{sec:energy}.

\section{Gevrey cutoffs and Gevrey--negligible terms}\label{sec:gevrey}

\subsection{Gevrey classes and cutoffs}

Fix $s>1$. A function $\phi\in C^\infty(\R)$ is of Gevrey class $G^s$ (with constants $M,B$) if $\|\phi^{(m)}\|_\infty\le MB^m(m!)^s$ for all $m\ge0$. The class $G^1$ is the class of real analytic functions, which contains no non--zero compactly supported function; for $s>1$ the class $G^s$ is non--quasianalytic by the Denjoy--Carleman theorem (\cite{Ho}, Theorem 1.3.8). We shall use the following quantitative cutoff, obtained by the infinite--convolution construction of H\"{o}rmander (\cite{Ho}, Chapter I, \S1.3; see also \cite{Ro}, Chapter 1).

\begin{fact}[Gevrey cutoff]\label{fact:cutoff}
For every $s>1$ there are a constant $A_s\ge1$ and a function $\vartheta\in C^\infty(\R)$ with $0\le\vartheta\le1$, $\vartheta=0$ on $(-\infty,0]$, $\vartheta=1$ on $[1,\infty)$, $\vartheta$ non--decreasing, and
\begin{equation}\label{eq:vartheta}
\|\vartheta^{(m)}\|_\infty\le A_s^{m+1}(m!)^s\qquad(m\ge0).
\end{equation}
\end{fact}
\begin{proof}
Put $b_s=(2\zeta(s))^{-1}$, $a_j=b_s(j+1)^{-s}$, and
\[
 q_j(x):=\frac{1}{2a_j}\,\mathbf 1_{[-a_j,a_j]}(x),\qquad j\ge0.
\]
Thus $\int q_j=1$ and $\sum_{j\ge0}a_j=1/2$. H\"{o}rmander's infinite--convolution argument gives a non--negative $C^\infty$ probability density
\[
 \rho_s=q_0*q_1*q_2*\cdots,
 \qquad \supp\rho_s\subset[-1/2,1/2].
\]
For $m\ge0$, write the remaining infinite convolution after $q_m$ as a probability measure $\nu_m$. Since
$Dq_j=(\delta_{-a_j}-\delta_{a_j})/(2a_j)$ has total variation $a_j^{-1}$,
\[
\begin{aligned}
D^m\rho_s&=(Dq_0)*\cdots*(Dq_{m-1})*q_m*\nu_m,\\
\|\rho_s^{(m)}\|_\infty
&\le \frac{1}{2a_m}\prod_{j=0}^{m-1}\frac1{a_j}
 =\frac12 b_s^{-(m+1)}((m+1)!)^s.
\end{aligned}
\]
Define
\[
 \vartheta(x):=\int_{-\infty}^{x-1/2}\rho_s(t)\,dt .
\]
Then $\vartheta$ is non--decreasing, equals $0$ for $x\le0$ and $1$ for $x\ge1$, and for $m\ge1$,
$\vartheta^{(m)}(x)=\rho_s^{(m-1)}(x-1/2)$. Enlarging a constant depending only on $s$ therefore gives \eqref{eq:vartheta}, while the case $m=0$ follows from $0\le\vartheta\le1$.
\end{proof}
Rescaling, $\vartheta(\cdot/w)$ has $m$--th derivative bounded by $A_s(A_s/w)^m(m!)^s$: a transition of width $w$ costs a factor $w^{-1}$ per derivative.

\subsection{Fourier decay of Gevrey functions}

\begin{lem}[Fourier decay]\label{lem:gevreyfourier}
Let $g\in C^\infty_c(\R)$ satisfy $\|g^{(m)}\|_{L^1}\le MB^m(m!)^s$ for all $m\ge0$. Then, with $c_s:=s(2\pi)^{1/s}/e$,
\begin{equation}\label{eq:gevreyfourier}
|\hat g(y)|\le M\,e^{s}\exp\!\Big(-c_s\Big(\frac{|y|}{B}\Big)^{1/s}\Big)\qquad(y\in\R).
\end{equation}
\end{lem}
\begin{proof}
Integrating by parts $m$ times, $|\hat g(y)|\le\|g^{(m)}\|_1(2\pi|y|)^{-m}\le M\big(Bm^s/(2\pi|y|)\big)^m$, using $m!\le m^m$. Put $\mu=(2\pi|y|/(e^sB))^{1/s}$. If $\mu<1$ the bound $|\hat g(y)|\le M\le Me^se^{-s\mu}$ holds trivially. If $\mu\ge1$ take $m=\lfloor\mu\rfloor\ge1$; then $Bm^s/(2\pi|y|)\le B\mu^s/(2\pi|y|)=e^{-s}$, so $|\hat g(y)|\le Me^{-sm}\le Me^{-s(\mu-1)}=Me^se^{-s\mu}$. Finally $s\mu=s(2\pi)^{1/s}e^{-1}(|y|/B)^{1/s}=c_s(|y|/B)^{1/s}$.
\end{proof}

\subsection{The cutoffs of the construction}\label{ssec:cutoffs}

Let $w=w_\lambda:=\lambda^{-3}$. Define the even additive cutoff
\begin{equation}\label{eq:theta}
\theta_\lambda(x):=\vartheta\Big(\frac{\lambda-w-|x|}{w}\Big),\qquad \theta_\lambda=1\ \text{on}\ [-\lambda+2w,\lambda-2w],\qquad \theta_\lambda=0\ \text{for}\ |x|\ge\lambda-w,
\end{equation}
\begin{equation}\label{eq:thetader}
\|\theta_\lambda^{(m)}\|_\infty\le A_s^{m+1}w^{-m}(m!)^s=A_s(A_s\lambda^3)^m(m!)^s .
\end{equation}
(For $\lambda>3$ the function is smooth at $x=0$ since $\vartheta\equiv1$ there.) The support of $(\theta_\lambda-1)h_\lambda$ (with $h_\lambda$ extended by zero outside $[-\lambda,\lambda]$) is contained in $L_\lambda:=\{\lambda-2\lambda^{-3}\le|x|\le\lambda\}$, of Lebesgue measure $4\lambda^{-3}$; on $L_\lambda$ Lemma \ref{lem:layer} applies with $T=2$. Since $\theta_\lambda$ is monotone on each side, $\int_\R|\theta'_\lambda|=2$.

The two repair bumps are
\begin{equation}\label{eq:bumps}
\phi_0(x):=\vartheta(2-2|x|),\qquad \phi_1(x):=x^2\phi_0(x),
\end{equation}
even, supported in $[-1,1]$, with $\phi_0=1$ on $[-\frac12,\frac12]$, in $G^s$ with constants depending on $s$ only, and
\begin{equation}\label{eq:M}
M:=\begin{pmatrix}\phi_0(0)&\phi_1(0)\\ \int\phi_0&\int\phi_1\end{pmatrix}=\begin{pmatrix}1&0\\ \int\phi_0&\int\phi_1\end{pmatrix},\qquad \det M=\int\phi_1>0 .
\end{equation}
The multiplicative cutoff, with $\eta_\lambda:=\lambda^{-4}$, is
\begin{equation}\label{eq:chil}
\chi_\lambda(u):=\vartheta\Big(\frac{\log u+\log\lambda}{\eta_\lambda}\Big),\qquad \chi_\lambda=0\ \text{for}\ u\le\lambda^{-1},\quad \chi_\lambda=1\ \text{for}\ u\ge\lambda^{-1}e^{\eta_\lambda},\quad |u\partial_u\chi_\lambda|\le A_s^2\lambda^4 .
\end{equation}
We call $S_\lambda:=[\lambda^{-1},\lambda^{-1}e^{\eta_\lambda}]$ the strip; its logarithmic measure is $\eta_\lambda=\lambda^{-4}$.

\subsection{Gevrey bounds for the prolate state and for $f_\lambda$}

\begin{lem}\label{lem:hderiv}
For $n=0,4$, $\lambda\ge\lambda_0$ and all $m\ge0$, $\sup_{|x|\le\lambda}|h_{n,\lambda}^{(m)}(x)|\le4\lambda^{1/2}(2\pi\lambda)^m$, and the same bound holds for $h_\lambda$ (with $|a_\lambda|+|b_\lambda|\le\sqrt2$, replacing $4$ by $6$).
\end{lem}
\begin{proof}
On $[-\lambda,\lambda]$, $h_{n,\lambda}=\chi_n^{-1}\hat h_{n,\lambda}$ and $\hat h_{n,\lambda}(x)=\int_{-\lambda}^\lambda h_{n,\lambda}(t)e^{2\pi itx}dt$, so $|\hat h_{n,\lambda}^{(m)}(x)|\le(2\pi\lambda)^m\|h_{n,\lambda}\|_1\le(2\pi\lambda)^m(2\lambda)^{1/2}$ by Cauchy--Schwarz; and $\chi_n\ge\frac12$ for $\lambda$ large.
\end{proof}

We anticipate from Section \ref{sec:repair} that the coefficients $c_{0,\lambda},c_{1,\lambda}$ of the bumps satisfy $|c_{0,\lambda}|+|c_{1,\lambda}|\le C\lambda^{-5/2}\delta_4(\lambda)^{1/2}\le1$.

\begin{lem}[Gevrey bounds for $f_\lambda$]\label{lem:fgevrey}
Let $f_\lambda=\theta_\lambda h_\lambda-c_{0,\lambda}\phi_0-c_{1,\lambda}\phi_1$ and $B_s:=A_s+1$. For $\lambda\ge\lambda_0(s)$ and all $m\ge0$,
\begin{equation}\label{eq:fgevrey}
\begin{aligned}
\|f_\lambda^{(m)}\|_\infty&\le C\lambda^{1/2}(B_s\lambda^3)^m(m!)^s,\\
\|f_\lambda^{(m)}\|_1&\le C\lambda^{3/2}(B_s\lambda^3)^m(m!)^s,\\
\|(xf_\lambda)^{(m)}\|_1&\le C\lambda^{5/2}(B_s\lambda^3)^m(m!)^s.
\end{aligned}
\end{equation}
\end{lem}
\begin{proof}
By Leibniz, \eqref{eq:theta} and Lemma \ref{lem:hderiv}, on $(-\lambda,\lambda)$ (outside, $\theta_\lambda h_\lambda\equiv0$),
\begin{align*}\|(\theta_\lambda h_\lambda)^{(m)}\|_\infty&\le\sum_{k=0}^m\binom mk A_s(A_s\lambda^3)^k(k!)^s\cdot6\lambda^{1/2}(2\pi\lambda)^{m-k}\\
&\le6A_s\lambda^{1/2}(m!)^s(A_s\lambda^3+2\pi\lambda)^m\le6A_s\lambda^{1/2}(m!)^s(B_s\lambda^3)^m ,\end{align*}
using $(k!)^s\le(m!)^s$, the binomial formula and $2\pi\lambda\le\lambda^3$. The bumps satisfy $\|\phi_i^{(m)}\|_\infty\le C_s^{m+1}(m!)^s$ with $C_s^m\le(B_s\lambda^3)^m$ for $\lambda$ large, and their coefficients are $\le1$. The $L^1$ bound follows from $\supp f_\lambda\subset[-\lambda,\lambda]$, and $(xf_\lambda)^{(m)}=xf_\lambda^{(m)}+mf_\lambda^{(m-1)}$ gives the last one since $m((m-1)!)^s(B_s\lambda^3)^{m-1}\le(m!)^s(B_s\lambda^3)^m$.
\end{proof}

\begin{cor}[far--frequency decay]\label{cor:far}
For all $y\in\R$,
\begin{equation}\label{eq:fardecay}
\begin{aligned}
|\hat f_\lambda(y)|&\le C\lambda^{3/2}\exp\!\Big(-c_s\Big(\frac{|y|}{B_s\lambda^3}\Big)^{1/s}\Big),\\
|y\,\partial_y\hat f_\lambda(y)|&=2\pi|y|\,|\widehat{xf_\lambda}(y)|\\
&\le C\lambda^{5/2}|y|\exp\!\Big(-c_s\Big(\frac{|y|}{B_s\lambda^3}\Big)^{1/s}\Big).
\end{aligned}
\end{equation}
\end{cor}
\begin{proof}
Lemma \ref{lem:gevreyfourier} applied to $f_\lambda$ and to $xf_\lambda$ with $B=B_s\lambda^3$.
\end{proof}

\begin{rem}
The Gevrey decay starts only at $|y|\sim\lambda^3=1/w_\lambda$, the Fourier scale of the cutoff: for $\lambda\le|y|\lesssim\lambda^3$ the bound \eqref{eq:fardecay} carries no information, and what controls $\hat f_\lambda$ there is the prolate tail of Lemma \ref{lem:radial} (Section \ref{sec:fourier}). Beyond $\lambda^3$ the decay is a stretched exponential, which becomes smaller than the leakage amplitude $\delta_4^{1/2}\asymp\lambda^{9/2}e^{-2\pi\lambda^2}$ only at $|y|\sim\lambda^{3+2s}$: this is the definition of $Y_\lambda$ below.
\end{rem}

\subsection{The threshold $Y_\lambda$ and the negligible terms}\label{ssec:negl}

Define
\begin{equation}\label{eq:Y}
Y_\lambda:=D_s\lambda^{3+2s},\qquad D_s:=B_s\Big(\frac{8\pi}{c_s}\Big)^{s},\qquad\text{so that}\qquad c_s\Big(\frac{y}{B_s\lambda^3}\Big)^{1/s}=8\pi\lambda^2\Big(\frac{y}{Y_\lambda}\Big)^{1/s}.
\end{equation}
Then by \eqref{eq:fardecay}, for $y\ge Y_\lambda$,
\begin{equation}\label{eq:beyondY}
|\hat f_\lambda(y)|\le C\lambda^{3/2}e^{-8\pi\lambda^2(y/Y_\lambda)^{1/s}},\qquad |y\partial_y\hat f_\lambda(y)|\le C\lambda^{5/2}y\,e^{-8\pi\lambda^2(y/Y_\lambda)^{1/s}}.
\end{equation}
Recall $e^{-4\pi\lambda^2}\le C\lambda^{-9}\delta_4(\lambda)$ by \eqref{eq:deltan}. We put $a:=8\pi\lambda^2$ and use repeatedly the elementary bound $\int_0^\infty e^{-(a/2)v^{1/s}}dv=s\Gamma(s)(a/2)^{-s}\le C\lambda^{-2s}$.

\begin{lem}[Gevrey--negligible terms]\label{lem:negl}
For $\lambda\ge\lambda_0(s)$:
\begin{itemize}
\item[(G1)] $\sup_{y\ge Y_\lambda}|\hat f_\lambda(y)|\le C\lambda^{3/2}e^{-8\pi\lambda^2}\le C\lambda^{-33/2}\delta_4^2$, and $\int_{Y_\lambda}^\infty|\hat f_\lambda(y)|dy\le C\lambda^{3/2-2s}Y_\lambda e^{-4\pi\lambda^2}\le C\lambda^{-3}\delta_4$.
\item[(G2)] $\int_{Y_\lambda}^\infty|\hat f_\lambda(y)|^2dy\le C\lambda^{3-2s}Y_\lambda e^{-8\pi\lambda^2}\le C\lambda^{-12}\delta_4^2$.
\item[(G3)] For every $u>0$: $\displaystyle\sum_{n\ge1,\ n/u\ge Y_\lambda}|\hat f_\lambda(n/u)|\le C\lambda^{3/2}e^{-4\pi\lambda^2}\big(1+\lambda^{-2s}Y_\lambda u\big)\le C\lambda^{-15/2}\delta_4\,(1+Y_\lambda u)$.
\item[(G4)] For $0<u\le Y_\lambda^{-1}$: $|K_\lambda(u)|\le C\lambda^{3/2}u^{-1/2}\exp\big(-4\pi\lambda^2(Y_\lambda u)^{-1/s}\big)$, and for every $\tau\ge0$,
$$\|K_\lambda\mathbf 1_{u\le e^{-\tau}Y_\lambda^{-1}}\|_{L^2(\dstar)}\le C\lambda^{s-6}\delta_4\,\exp\!\big(-2\pi\lambda^2(e^{\tau/s}-1)\big).$$
\item[(G5)] For $0<u\le Y_\lambda^{-1}$,
\[
 |u\partial_uK_\lambda(u)|
 \le C\lambda^{5/2}Y_\lambda u^{-1/2}
 \exp\!\big(-4\pi\lambda^2(Y_\lambda u)^{-1/s}\big),
\]
and, for every $\tau\ge0$,
\[
 \big\|(u\partial_uK_\lambda)
       \mathbf 1_{u\le e^{-\tau}Y_\lambda^{-1}}\big\|_{L^2(\dstar)}
 \le C\lambda^{4s+1}\delta_4
 \exp\!\big(-2\pi\lambda^2(e^{\tau/s}-1)\big).
\]
\end{itemize}
\end{lem}
\begin{proof}
(G1): the supremum bound is \eqref{eq:beyondY} at $y=Y_\lambda$. For the integral, use
\[
\begin{aligned}
\int_Y^\infty e^{-a(y/Y)^{1/s}}\,dy
&=Y\int_1^\infty e^{-av^{1/s}}\,dv\\
&\le Ye^{-a/2}\int_0^\infty e^{-(a/2)v^{1/s}}\,dv
\le CY\lambda^{-2s}e^{-4\pi\lambda^2}.
\end{aligned}
\]
Then $\lambda^{3/2-2s}Y_\lambda\lambda^{-9}=D_s\lambda^{-9/2}\le C\lambda^{-3}$ for $s\ge1$. (G2): same with $a$ replaced by $2a$. (G3): put $N_0:=Y_\lambda u$. For $n\ge N_0$, $(n/N_0)^{1/s}\ge1$, so $e^{-a(n/N_0)^{1/s}}\le e^{-a/2}e^{-(a/2)(n/N_0)^{1/s}}$, and $\sum_{n\ge N_0}e^{-(a/2)(n/N_0)^{1/s}}\le1+\int_{N_0}^\infty e^{-(a/2)(x/N_0)^{1/s}}dx\le1+N_0\,s\Gamma(s)(a/2)^{-s}$. (G4): for $u\le Y_\lambda^{-1}$ all $n/u\ge Y_\lambda$, and with $N_0=Y_\lambda u\le1$ one has $(n/N_0)^{1/s}\ge\frac12N_0^{-1/s}+\frac12(n/N_0)^{1/s}$ for $n\ge1$, so $|K_\lambda(u)|\le u^{-1/2}\sum_n|\hat f_\lambda(n/u)|\le C\lambda^{3/2}u^{-1/2}e^{-(a/2)N_0^{-1/s}}\big(1+N_0s\Gamma(s)(a/2)^{-s}\big)$, which is the first claim. For the second, with $v=Y_\lambda u$,
\begin{align*}\int_0^{e^{-\tau}/Y_\lambda}|K_\lambda|^2\dstar&\le C\lambda^3Y_\lambda\int_0^{e^{-\tau}}v^{-2}e^{-8\pi\lambda^2v^{-1/s}}dv\\
&\le C\lambda^3Y_\lambda e^{-4\pi\lambda^2e^{\tau/s}}\int_0^1v^{-2}e^{-4\pi\lambda^2v^{-1/s}}dv ,\end{align*}
since $v^{-1/s}\ge e^{\tau/s}$ on the range. Finally $e^{-4\pi\lambda^2v^{-1/s}}\le e^{-4\pi(\lambda^2-1)}e^{-4\pi v^{-1/s}}$ for $v\le1$, and $\kappa_s:=\int_0^1v^{-2}e^{-4\pi v^{-1/s}}dv<\infty$; so the square of the norm is bounded by
\[
C\lambda^3Y_\lambda e^{-8\pi\lambda^2}e^{-4\pi\lambda^2(e^{\tau/s}-1)}
\le C\lambda^{3+3+2s-18}\delta_4^2e^{-4\pi\lambda^2(e^{\tau/s}-1)}.
\]
(G5): put $H_\lambda(y):=y\partial_y\hat f_\lambda(y)
+\tfrac12\hat f_\lambda(y)$. By \eqref{eq:beyondY}, for $v\ge1$,
\[
 |H_\lambda(Y_\lambda v)|
 \le C\lambda^{5/2}Y_\lambda v e^{-av^{1/s}}
 \le C\lambda^{5/2}Y_\lambda e^{-(3a/4)v^{1/s}},
\]
where the last inequality uses
$\sup_{v\ge1}v e^{-(a/4)v^{1/s}}\le C_s$ for $\lambda\ge1$.
For $N_0=Y_\lambda u\le1$, termwise differentiation of the
Poisson series gives
\begin{align*}
 |u\partial_uK_\lambda(u)|
 &\le u^{-1/2}\sum_{n\ge1}|H_\lambda(n/u)|\\
 &\le C\lambda^{5/2}Y_\lambda u^{-1/2}
       e^{-(a/2)N_0^{-1/s}}
       \sum_{n\ge1}e^{-(a/4)(n/N_0)^{1/s}}\\
 &\le C\lambda^{5/2}Y_\lambda u^{-1/2}
       e^{-(a/2)N_0^{-1/s}},
\end{align*}
since the last sum is bounded by
$1+N_0s\Gamma(s)(a/4)^{-s}\le C_s$.
Repeating the integral estimate in (G4) therefore gives
\begin{align*}
 \big\|(u\partial_uK_\lambda)
       \mathbf 1_{u\le e^{-\tau}/Y_\lambda}\big\|^2
 &\le C\lambda^5Y_\lambda^3 e^{-8\pi\lambda^2}
       e^{-4\pi\lambda^2(e^{\tau/s}-1)}\\
 &\le C\lambda^{6s-4}\delta_4^2
       e^{-4\pi\lambda^2(e^{\tau/s}-1)}.
\end{align*}
Taking square roots proves the stronger prefactor
$\lambda^{3s-2}$, and hence the stated $\lambda^{4s+1}$ bound.
The same estimate for $H_\lambda$ also gives, for every $u>0$,
\[
 \sum_{\substack{n\ge1\\ n/u\ge Y_\lambda}}
       |H_\lambda(n/u)|
 \le C\lambda^{5/2}Y_\lambda e^{-4\pi\lambda^2}
       (1+Y_\lambda u).
\]
Indeed, with $N_0=Y_\lambda u$, extract $e^{-a/2}$ and bound
$\sum_{n\ge1,\,n\ge N_0}e^{-(a/4)(n/N_0)^{1/s}}$
by $1+N_0s\Gamma(s)(a/4)^{-s}$.
\end{proof}

In the logarithmic variable $t=\log u$, (G4) gives double-exponential decay for $t\le-\log Y_\lambda$, with prefactor $C\lambda^{3/2}e^{-t/2}$. The effective interval between this rapidly decreasing tail and $t=-\log\lambda$ has length
\begin{equation}\label{eq:length}
\log(Y_\lambda/\lambda)=(2+2s)\log\lambda+\log D_s .
\end{equation}
The transition strip adds only $\eta_\lambda=\lambda^{-4}$ to this length. This logarithmic scale enters the alias and prime-sum bounds; the archimedean logarithm is controlled separately by the derivative estimate in Proposition \ref{prop:Rprime}.

\section{The repair $f_\lambda$}\label{sec:repair}

Let $g_\lambda:=\theta_\lambda h_\lambda$ and define $(c_{0,\lambda},c_{1,\lambda})$ by $M\binom{c_{0,\lambda}}{c_{1,\lambda}}=\binom{g_\lambda(0)}{\int g_\lambda}$, i.e. $c_{0,\lambda}=g_\lambda(0)=h_\lambda(0)$, $c_{1,\lambda}=(\int g_\lambda-c_{0,\lambda}\int\phi_0)/\int\phi_1$, and
\begin{equation}\label{eq:f}
f_\lambda:=g_\lambda-c_{0,\lambda}\phi_0-c_{1,\lambda}\phi_1,\qquad d_\lambda:=f_\lambda-h_\lambda=(\theta_\lambda-1)h_\lambda-c_{0,\lambda}\phi_0-c_{1,\lambda}\phi_1 .
\end{equation}
Next Theorem gives  a sharp form of Theorem 3.1 of \cite{K}.
\begin{thm}\label{thm:repair}
$f_\lambda\in\cS_0^{ev}$ is even, of class $G^s$, supported in $[-\lambda+w_\lambda,\lambda-w_\lambda]$, hence $K_\lambda:=\cE(f_\lambda)\in\Rad(QW)$ by \eqref{eq:rad}, and, with $\delta=\delta_4(\lambda)$,
\begin{align}
&|c_{0,\lambda}|+|c_{1,\lambda}|\le C\lambda^{-5/2}\delta^{1/2},\label{eq:cbound}\\
&\|d_\lambda\|_2\le C\lambda^{-1}\delta^{1/2},\qquad \|d_\lambda\|_\infty\le C\lambda^{1/2}\delta^{1/2},\qquad \|d_\lambda\|_1\le C\lambda^{-5/2}\delta^{1/2},\qquad \|xd_\lambda\|_1\le C\lambda^{-3/2}\delta^{1/2},\label{eq:dbounds}
\end{align}
The distributional derivative $d_\lambda'$ is a measure and we denote by $\|d_\lambda'\|_1$ its norm, \ie the total variation of the bounded variation function $d_\lambda$. One then has
\begin{equation}
\|d_\lambda'\|_1\le C\lambda^{1/2}\delta^{1/2},\qquad \|(xd_\lambda)'\|_1\le C\lambda^{3/2}\delta^{1/2}.\label{eq:dprime}
\end{equation}
\end{thm}
\begin{proof}
Support, parity and Gevrey regularity are clear from \eqref{eq:theta}--\eqref{eq:bumps}. By construction $f_\lambda(0)=g_\lambda(0)-c_{0,\lambda}=0$ and $\int f_\lambda=\int g_\lambda-c_{0,\lambda}\int\phi_0-c_{1,\lambda}\int\phi_1=0$, so $f_\lambda\in\cS_0^{ev}$.

On $L_\lambda$ (Lemma \ref{lem:layer} with $T=2$) $|h_\lambda|\le C\lambda^{1/2}\delta^{1/2}$ and $|h'_\lambda|\le C\lambda^{7/2}\delta^{1/2}$; $(\theta_\lambda-1)h_\lambda$ is supported in $L_\lambda$, of measure $4\lambda^{-3}$, and $|\theta_\lambda-1|\le1$. Hence
$$\|(\theta_\lambda-1)h_\lambda\|_2\le(4\lambda^{-3})^{1/2}C\lambda^{1/2}\delta^{1/2}=C\lambda^{-1}\delta^{1/2},\qquad \|(\theta_\lambda-1)h_\lambda\|_1\le4\lambda^{-3}C\lambda^{1/2}\delta^{1/2}=C\lambda^{-5/2}\delta^{1/2}.$$
Since $\int h_\lambda=0$, $\int g_\lambda=\int(\theta_\lambda-1)h_\lambda$, so $|\int g_\lambda|\le C\lambda^{-5/2}\delta^{1/2}$; and $|g_\lambda(0)|=|h_\lambda(0)|\le C\delta$ by \eqref{eq:h0}. As $M$ is a fixed invertible matrix, \eqref{eq:cbound} follows. The bumps then contribute at most $C\lambda^{-5/2}\delta^{1/2}$ to each of the norms in \eqref{eq:dbounds}--\eqref{eq:dprime} (their $L^1$, $L^\infty$, $L^2$ norms and those of their derivatives are fixed constants), which gives \eqref{eq:dbounds} together with $\|xd_\lambda\|_1\le\lambda\|d_\lambda\|_1$.

For \eqref{eq:dprime}: At each endpoint the jump of $d_\lambda$ has magnitude $|h_\lambda(\lambda)|$ and Proposition \ref{prop:endpoint} gives $|h_\lambda(\lambda)|\leq C\lambda^{1/2}\delta^{1/2}$. On the endpoint layer one  has
$$
\left|h_\lambda(x)\right| \leq C \lambda^{1 / 2} \delta^{1 / 2}, \quad\left|h_\lambda^{\prime}(x)\right| \leq C \lambda^{7 / 2} \delta^{1 / 2},
$$
and the layer has width $O\left(\lambda^{-3}\right)$. Therefore the absolutely continuous part satisfies
$$
\int\left|\left(\theta_\lambda-1\right) h_\lambda^{\prime}\right| \leq C \lambda^{-3} \lambda^{7 / 2} \delta_4^{1 / 2}=C \lambda^{1 / 2} \delta^{1 / 2},
$$
and adding the contribution of the jump gives the same estimate. Moreover
$$
\int\left|\theta_\lambda^{\prime} h_\lambda\right| \leq\left(\int\left|\theta_\lambda^{\prime}\right|\right) \sup _{L_\lambda}\left|h_\lambda\right| \leq 2C \lambda^{1 / 2} \delta^{1 / 2} .
$$    Finally $(xd_\lambda)'=d_\lambda+xd_\lambda'$ and $\|xd'_\lambda\|_1\le\lambda\|d'_\lambda\|_1$.
\end{proof}

\begin{rem}[on the optimal width $w_\lambda=\lambda^{-3}$]
The two terms of $\|d'_\lambda\|_1$ are $\int|\theta'_\lambda|\sup_{L_\lambda}|h_\lambda|$, independent of $w$, and $\|(\theta_\lambda-1)h'_\lambda\|_1\le4w\cdot C_T\lambda^3|h_\lambda(\lambda)|$ with $T=w\lambda^3$; they are both of the size $|h_\lambda(\lambda)|$ exactly when $w\lambda^3=O(1)$, and it is the logarithmic derivative $\lambda^3$ of Lemma \ref{lem:frob} which enters here. A wider window is excluded because $\sup_{L}|h_\lambda|$ grows like $e^{2\pi\sqrt{2T}}$; a narrower one is allowed but raises the Gevrey scale $1/w$, hence $Y_\lambda$ and the truncation dimension.
\end{rem}

\section{The additive Fourier transform of $f_\lambda$}\label{sec:fourier}
Next Proposition describes three different zones for the size of $|\hat f_\lambda(y)|$.
\begin{prop}\label{prop:fhat}
With $\Phi_\lambda$ as in \eqref{eq:hhat} and $\delta=\delta_4(\lambda)$:
\begin{itemize}
\item[(i)] for $\lambda\le y\le Y_\lambda$: $|\hat f_\lambda(y)|\le C\lambda^{1/2}\delta^{1/2}\Phi_\lambda(y)$; in particular $|\hat f_\lambda(y)|\le C\lambda^{1/2}\delta^{1/2}/y$ for $y\ge2\lambda(1-\lambda^{-4})$;
\item[(ii)] for $y\ge Y_\lambda$: the Gevrey bound \eqref{eq:beyondY};
\item[(iii)] just inside the band, for $\lambda(1-\lambda^{-4})\le y\le\lambda$: $|\hat f_\lambda(y)|\le C\lambda^{1/2}\delta^{1/2}$;
\item[(iv)] for $\lambda\le y\le Y_\lambda$: $|y\partial_y\hat f_\lambda(y)|\le C\lambda^{5/2}\delta^{1/2}y^2$.
\end{itemize}
\end{prop}
\begin{proof}
Write $\hat f_\lambda=\hat h_\lambda+\hat d_\lambda$ with $\hat h_\lambda=a_\lambda\hat h_{0,\lambda}+b_\lambda\hat h_{4,\lambda}$. (i): Lemma \ref{lem:radial} bounds $|\hat h_\lambda(y)|$ by $C\lambda^{1/2}\delta^{1/2}\Phi_\lambda(y)$. For $\hat d_\lambda$ we have the two bounds $|\hat d_\lambda(y)|\le\|d_\lambda\|_1\le C\lambda^{-5/2}\delta^{1/2}$ and $|\hat d_\lambda(y)|\le\|d'_\lambda\|_1/(2\pi|y|)\le C\lambda^{1/2}\delta^{1/2}/y$ (Theorem \ref{thm:repair}). Since $\Phi_\lambda(y)\ge\lambda^{-1}$ on $[\lambda,2\lambda]$ and $\Phi_\lambda(y)=1/y$ beyond, $|\hat d_\lambda(y)|\le C\lambda^{1/2}\delta^{1/2}\Phi_\lambda(y)$ in both ranges. For $2\lambda(1-\lambda^{-4})\le y\le2\lambda$, $\Phi_\lambda(y)\le\lambda^{-1}(1-2\lambda^{-4})^{-1/4}\le4/y$. (ii) is \eqref{eq:beyondY}. (iii): for such $y$, $\hat h_\lambda(y)=a_\lambda\chi_0h_{0,\lambda}(y)+b_\lambda\chi_4h_{4,\lambda}(y)$ with $\lambda-y\le\lambda^{-3}$, so Lemma \ref{lem:layer} with $T=1$ gives $|\hat h_\lambda(y)|\le C\lambda^{1/2}\delta^{1/2}$, and $|\hat d_\lambda|\le\|d_\lambda\|_1$. (iv): Lemma \ref{lem:radialder} for $\hat h_\lambda$, and $|y\partial_y\hat d_\lambda(y)|=2\pi y|\widehat{xd_\lambda}(y)|\le2\pi y\|xd_\lambda\|_1\le C\lambda^{-3/2}\delta^{1/2}y$.
\end{proof}

\begin{rem}
On $[\lambda,\lambda^3]$ the bound (i) is saturated by $\hat h_\lambda$ alone: the repair never becomes the bottleneck. Beyond $y\sim\lambda^3$ the Gevrey decay of $\hat f_\lambda$ forces $\hat d_\lambda$ to cancel the $1/y$ tail of $\hat h_\lambda$, which is consistent with $\|d'_\lambda\|_1\asymp|h_\lambda(\lambda)|$.
\end{rem}

\section{The lower tail $r_\lambda$}\label{sec:tail}

Recall $K_\lambda=\cE(f_\lambda)$, which vanishes for $u>\lambda$, and
\begin{equation}\label{eq:kr}
k_\lambda:=\chi_\lambda K_\lambda,\qquad r_\lambda:=(1-\chi_\lambda)K_\lambda,\qquad K_\lambda=k_\lambda+r_\lambda ,
\end{equation}
so that $k_\lambda$ is smooth (indeed $G^s$ in $\log u$), supported in $[\lambda^{-1},\lambda]$ and flat at both ends (at $u=\lambda$ because $K_\lambda(u)=u^{1/2}f_\lambda(u)$ for $u>\lambda/2$ by Lemma \ref{lem:E2}), while $r_\lambda$ is supported in $(0,\lambda^{-1}e^{\eta_\lambda}]$. We write $R_\lambda(t)=r_\lambda(e^t)$, $t_\lambda:=-\log\lambda$, and $\delta=\delta_4(\lambda)$.

\subsection{Alias decomposition}

\begin{lem}\label{lem:alias}
For $0<u\le\lambda^{-1}e^{\eta_\lambda}$,
\begin{equation}\label{eq:aliasdec}
r_\lambda(u)=(1-\chi_\lambda(u))\sum_{n\ge1}T_n(u),\qquad T_n(u):=u^{-1/2}\hat f_\lambda(n/u),
\end{equation}
and for every $U>0$, $n\ge1$, $t=\pm 1/2$,
\begin{equation}\label{eq:aliasnorm}
\begin{aligned}
\int_0^U|T_n(u)|^2\,\dstar
&=\frac1n\int_{n/U}^\infty|\hat f_\lambda(y)|^2\,dy,\\
\int_0^U|T_n(u)|u^{t}\dstar
&=n^{t-1/2}\int_{n/U}^\infty|\hat f_\lambda(y)|\,y^{-t-1/2}\,dy.
\end{aligned}
\end{equation}
\end{lem}
\begin{proof}
\eqref{eq:aliasdec} is \eqref{eq:poisson}. For \eqref{eq:aliasnorm} substitute $y=n/u$, so $du/u=-dy/y$ and $u^{-1}=y/n$. Thus
\[
\int_0^U u^{-1}|\hat f_\lambda(n/u)|^2\,\frac{du}{u}
=\int_{n/U}^\infty\frac yn |\hat f_\lambda(y)|^2\,\frac{dy}{y}.
\]
The weighted identity is obtained by the same substitution.
\end{proof}

We shall write $n_*$ for the smallest integer with $n_*\lambda e^{-\eta_\lambda}\ge Y_\lambda$, so that $n\ge n_*$ and $u\le\lambda^{-1}e^{\eta_\lambda}$ imply $n/u\ge Y_\lambda$; note $n_*\le2Y_\lambda/\lambda$.

\subsection{The $L^2$ norm}

\begin{prop}\label{prop:rL2}
\begin{gather*}\Big\|(1-\chi_\lambda)T_1\Big\|^2\le\frac8{11}\,\delta\,(1+C\lambda^{-1}),\qquad \|T_n\mathbf 1_{u\le\lambda^{-1}e^{\eta_\lambda}}\|\le\frac{C\delta^{1/2}}{n}\ \ (2\le n<n_*),\\
\|r_\lambda\|\le C\delta^{1/2}\log\lambda ,\qquad \|r_\lambda\|^2\le C\delta(\log\lambda)^2 .\end{gather*}
\end{prop}
\begin{proof}
$n=1$: by \eqref{eq:aliasnorm} with $U=\lambda^{-1}e^{\eta_\lambda}$, $\|(1-\chi_\lambda)T_1\|^2\le\int_{\lambda e^{-\eta_\lambda}}^\infty|\hat f_\lambda|^2=\int_\lambda^\infty|\hat f_\lambda|^2+\int_{\lambda e^{-\eta_\lambda}}^\lambda|\hat f_\lambda|^2$. By Minkowski, \eqref{eq:leak2} and $\|\hat d_\lambda\|_2=\|d_\lambda\|_2\le C\lambda^{-1}\delta^{1/2}$,
$$\Big(\int_\lambda^\infty|\hat f_\lambda|^2\Big)^{1/2}\le\Big(\int_{y>\lambda}|\hat h_\lambda|^2\Big)^{1/2}+\|d_\lambda\|_2\le\Big(\frac8{11}\Big)^{1/2}\delta^{1/2}(1+C\lambda^{-1}),$$
while the second integral is at most $\lambda\eta_\lambda\cdot(C\lambda^{1/2}\delta^{1/2})^2=C\lambda^{-2}\delta$ by Proposition \ref{prop:fhat}(iii). This is the first claim: \emph{the $n=1$ part of $\|r_\lambda\|^2$ is the Fourier leakage energy \eqref{eq:leak2} of the two--mode state}, up to $O(\lambda^{-1})$.

$2\le n<n_*$: by \eqref{eq:aliasnorm} and Proposition \ref{prop:fhat}(i) (the range $y\ge n\lambda e^{-\eta_\lambda}\ge2\lambda(1-\lambda^{-4})$ is covered),
$\|T_n\mathbf 1_{u\le U}\|^2\le\frac1n\int_{n\lambda e^{-\eta_\lambda}}^\infty C\lambda\delta\,y^{-2}dy\le\frac{C\delta}{n^2}$ (for $y\ge Y_\lambda$ use (G2), which is negligible).

Far aliases and small $u$: on $u\le Y_\lambda^{-1}$, $|r_\lambda|\le|K_\lambda|$ and (G4) with $\tau=0$ gives $\|r_\lambda\mathbf 1_{u\le Y_\lambda^{-1}}\|\le C\lambda^{s-6}\delta$. On $Y_\lambda^{-1}<u\le\lambda^{-1}e^{\eta_\lambda}$, (G3) gives $|\sum_{n\ge n_*}T_n(u)|\le u^{-1/2}C\lambda^{-15/2}\delta(1+Y_\lambda u)\le C\lambda^{-15/2}\delta\,Y_\lambda u^{1/2}$, whose $L^2(\dstar)$ norm on $u\le\lambda^{-1}e^{\eta}$ is $\le C\lambda^{-15/2}\delta Y_\lambda(\lambda^{-1}e^{\eta})^{1/2}\le C\lambda^{2s-5}\delta$.

Summing, by the triangle inequality,
$$\|r_\lambda\|\le\Big(\frac8{11}\Big)^{1/2}\delta^{1/2}(1+C\lambda^{-1})+C\delta^{1/2}\sum_{n=2}^{n_*-1}\frac1n+C\lambda^{2s-5}\delta\le C\delta^{1/2}\big(1+\log(2Y_\lambda/\lambda)\big)\le C\delta^{1/2}\log\lambda .$$
\end{proof}

\begin{rem}
The factor $\log\lambda$ comes only from the triangle inequality $\|\sum T_n\|\le\sum\|T_n\|$, i.e. from ignoring the geometry of the aliases: if the $T_n$ were orthogonal one would get $\|r_\lambda\|^2\le\delta\sum n^{-2}=O(\delta)$. See Remark \ref{rem:zeta} for a conjectured sharper asymptotic.
\end{rem}

\subsection{Pointwise bounds}

\begin{prop}\label{prop:rpoint}
\begin{itemize}
\item[(i)] For $Y_\lambda^{-1}\le u\le(2\lambda)^{-1}$:
\[
|r_\lambda(u)|\le C\lambda^{1/2}\delta^{1/2}u^{1/2}\big(1+\log(Y_\lambda u)\big)
\le C\lambda^{1/2}\delta^{1/2}u^{1/2}\log\lambda;
\]
equivalently
\begin{equation}\label{eq:Rexp}
|R_\lambda(t)|\le C\delta^{1/2}(\log\lambda)\,e^{(t-t_\lambda)/2}\qquad(-\log Y_\lambda\le t\le t_\lambda-\log2).
\end{equation}
\item[(ii)] For $(2\lambda)^{-1}\le u\le\lambda^{-1}e^{\eta_\lambda}$ (i.e. $t_\lambda-\log2\le t\le t_\lambda+\eta_\lambda$): $|r_\lambda(u)|\le|K_\lambda(u)|\le C\lambda\delta^{1/2}$. More precisely, for $(2\lambda)^{-1}\le u\le\lambda^{-1}$, $|r_\lambda(u)|\le C\lambda\delta^{1/2}\min\{1,\lambda^{-1}(1/(\lambda u)-1)^{-1/4}\}+C\delta^{1/2}\log\lambda$.
\item[(iii)] For $u\le Y_\lambda^{-1}$: the double--exponential bound (G4).
\end{itemize}
\end{prop}
\begin{proof}
(i): for $u\le(2\lambda)^{-1}$ every $n/u\ge2\lambda$, so by Proposition \ref{prop:fhat}(i) $|\hat f_\lambda(n/u)|\le C\lambda^{1/2}\delta^{1/2}u/n$ for $n/u<Y_\lambda$, and $\sum_{n<Y_\lambda u}u/n\le u(1+\log(Y_\lambda u))$; the terms with $n/u\ge Y_\lambda$ are bounded by (G3), which for $u\ge Y_\lambda^{-1}$ is $\le C\lambda^{-15/2}\delta Y_\lambda u\le C\lambda^{1/2}\delta^{1/2}u\cdot(\lambda^{-8}Y_\lambda\delta^{1/2})$, a negligible correction. Multiply by $u^{-1/2}$. For \eqref{eq:Rexp} note $u^{1/2}=e^{t/2}=\lambda^{-1/2}e^{(t-t_\lambda)/2}$ and $Y_\lambda u\le Y_\lambda/\lambda$. (ii): the $n=1$ term is $u^{-1/2}|\hat f_\lambda(1/u)|$ with $1/u\in[\lambda e^{-\eta_\lambda},2\lambda]$, bounded by $C\lambda\delta^{1/2}\Phi_\lambda(1/u)$ (resp. $C\lambda\delta^{1/2}$ inside the band) by Proposition \ref{prop:fhat}(i),(iii), where $\Phi_\lambda(1/u)=\min\{1,\lambda^{-1}(1/(\lambda u)-1)^{-1/4}\}$; the terms $n\ge2$ have $n/u\ge2\lambda(1-\lambda^{-4})$ and are bounded as in (i) by $u^{-1/2}C\lambda^{1/2}\delta^{1/2}u\log\lambda\le C\delta^{1/2}\log\lambda$.
\end{proof}

\begin{rem}
In (ii) the peak value $\lambda\delta^{1/2}$ is attained only for $1/(\lambda u)-1\lesssim\lambda^{-4}$, i.e. on a logarithmic window of width $\lambda^{-4}$ at $u=\lambda^{-1}$: the additive layer of width $\lambda^{-3}$ at $y=\lambda$ becomes a log--window of width $\lambda^{-4}$ in $u$, which is why $\eta_\lambda=\lambda^{-4}$ is the natural width of the strip. Its $L^2$ mass, $\int\lambda^2\delta\min\{1,\lambda^{-2}(t_\lambda-t)^{-1/2}\}dt=O(\delta)$, is already contained in the exact $n=1$ term of Proposition \ref{prop:rL2}. The pointwise bound (ii) is never used in $L^2$ form.
\end{rem}

\begin{cor}[correlation input]\label{cor:tailnorm}
For $0\le\varsigma\le\log(Y_\lambda/\lambda)$,
\begin{equation}\label{eq:tailnorm}
\|R_\lambda\mathbf 1_{t\le t_\lambda-\varsigma}\|_2\le C\delta^{1/2}(\log\lambda)\,e^{-\varsigma/2},
\end{equation}
and for $\varsigma\ge\log(Y_\lambda/\lambda)$, with $\tau=\varsigma-\log(Y_\lambda/\lambda)$,
$\|R_\lambda\mathbf 1_{t\le t_\lambda-\varsigma}\|_2\le C\lambda^{s-6}\delta\exp(-2\pi\lambda^2(e^{\tau/s}-1))$.
\end{cor}
\begin{proof}
For $\varsigma\ge\log2$ the range $t\le t_\lambda-\varsigma$ lies in the domain of \eqref{eq:Rexp} plus $t\le-\log Y_\lambda$:
$$\int_{-\log Y_\lambda}^{t_\lambda-\varsigma}C\delta\log^2\lambda\,e^{t-t_\lambda}dt\le C\delta\log^2\lambda\,e^{-\varsigma},$$ and the part $t\le-\log Y_\lambda$ is $\le C\lambda^{2s-12}\delta^2$ by (G4), which is $\le C\delta\log^2\lambda\,e^{-\varsigma}$ as long as $e^{\varsigma}\le Y_\lambda/\lambda$. For $0\le\varsigma\le\log2$ use $\|R_\lambda\mathbf 1_{t\le t_\lambda-\varsigma}\|\le\|R_\lambda\|\le C\delta^{1/2}\log\lambda\le\sqrt2C\delta^{1/2}\log\lambda\,e^{-\varsigma/2}$ (Proposition \ref{prop:rL2}). The last assertion is (G4) since $t_\lambda-\varsigma=-\log Y_\lambda-\tau$.
\end{proof}

\subsection{A polynomial bound for the derivative}

\begin{prop}\label{prop:Rprime}
$R_\lambda\in C^1(\R)$ and $\|R'_\lambda\|_2\le C\lambda^{P_s}\delta^{1/2}$ with $P_s=11+6s$.
\end{prop}
\begin{proof}
$R'_\lambda(t)=(u\partial_ur_\lambda)(e^t)$ and $u\partial_ur_\lambda=(1-\chi_\lambda)\,u\partial_uK_\lambda-(u\partial_u\chi_\lambda)K_\lambda$. The second term is supported in $S_\lambda$, where $|u\partial_u\chi_\lambda|\le A_s^2\lambda^4$ and $|K_\lambda|\le C\lambda\delta^{1/2}$ (Proposition \ref{prop:rpoint}(ii)); its $L^2(\dstar)$ norm is $\le C\lambda^5\delta^{1/2}\eta_\lambda^{1/2}=C\lambda^3\delta^{1/2}$. For the first, differentiating \eqref{eq:aliasdec} termwise (legitimate: the differentiated series converges locally uniformly on $u>0$ by \eqref{eq:fardecay}),
$$u\partial_u\big(u^{-1/2}\hat f_\lambda(n/u)\big)=-u^{-1/2}\big(\tfrac12\hat f_\lambda+y\hat f_\lambda'\big)(n/u)=-u^{-1/2}(A\hat f_\lambda)(n/u),\qquad A:=y\partial_y+\tfrac12 ,$$
which is (55) of \cite{K}. There is one short endpoint interval to separate for the first alias. Since $\eta_\lambda=\lambda^{-4}$,
\[
0\le \lambda-\lambda e^{-\eta_\lambda}\le \lambda\eta_\lambda=\lambda^{-3}.
\]
Hence, for $\lambda e^{-\eta_\lambda}\le y\le\lambda$, the endpoint-layer estimate of Lemma \ref{lem:layer} (with $T=1$), together with $\hat h_\lambda=a_\lambda\chi_0h_{0,\lambda}+b_\lambda\chi_4h_{4,\lambda}$ on the band, gives
\[
 |\hat h_\lambda(y)|\le C\lambda^{1/2}\delta^{1/2},\qquad
 |y\partial_y\hat h_\lambda(y)|\le C\lambda^{9/2}\delta^{1/2}.
\]
Moreover, by \eqref{eq:dbounds},
\[
 |y\partial_y\hat d_\lambda(y)|
 =2\pi y\,|\widehat{x d_\lambda}(y)|
 \le C\lambda^{-1/2}\delta^{1/2},
 \qquad |\hat d_\lambda(y)|\le C\lambda^{-5/2}\delta^{1/2}.
\]
Thus
\[
 \int_{\lambda e^{-\eta_\lambda}}^\lambda
 |A\hat f_\lambda(y)|^2\,dy
 \le C\lambda^6\delta.
\]
For $n\ge2$ the lower limit satisfies
$n\lambda e^{-\eta_\lambda}\ge\lambda$ for sufficiently large $\lambda$;
for $n=1$ the part below $\lambda$ is covered by the preceding
endpoint-strip estimate. Put $U_\lambda:=\lambda^{-1}e^{\eta_\lambda}$
and split the differentiated alias sum according to whether
$n/u<Y_\lambda$ or $n/u\ge Y_\lambda$. In the first part only
$n<n_*$ occur. On $[\lambda,Y_\lambda]$, Proposition
\ref{prop:fhat}(iv) gives
$|A\hat f_\lambda(y)|\le C\lambda^{5/2}\delta^{1/2}y^2$.
Thus the change of variables in \eqref{eq:aliasnorm} gives
\begin{align*}
 &\big\|u^{-1/2}(A\hat f_\lambda)(n/\cdot)
   \mathbf 1_{\{u\le U_\lambda,\ n/u<Y_\lambda\}}\big\|^2\\
 &\qquad\le \mathbf 1_{\{n=1\}}C\lambda^6\delta
  +\frac1n\int_{\max\{\lambda,n/U_\lambda\}}^{Y_\lambda}
      C\lambda^5\delta y^4\,dy\\
 &\qquad\le \mathbf 1_{\{n=1\}}C\lambda^6\delta
  +\frac{C}{n}\lambda^5\delta Y_\lambda^5.
\end{align*}
Since $\sum_{n<n_*}n^{-1/2}\le C(Y_\lambda/\lambda)^{1/2}$,
the triangle inequality bounds this part by
\[
 C\lambda^3\delta^{1/2}
 +C\lambda^{5/2}\delta^{1/2}Y_\lambda^{5/2}
       (Y_\lambda/\lambda)^{1/2}.
\]
On $0<u\le Y_\lambda^{-1}$, all frequencies are at least
$Y_\lambda$, and (G5) bounds the full differentiated sum by
$C\lambda^{4s+1}\delta$ in $L^2(\dstar)$.
On $Y_\lambda^{-1}<u\le U_\lambda$, use
the high-frequency estimate proved after (G5) to obtain
\[
 u^{-1/2}\sum_{\substack{n\ge1\\ n/u\ge Y_\lambda}}
     |(A\hat f_\lambda)(n/u)|
 \le C\lambda^{5/2}Y_\lambda^2e^{-4\pi\lambda^2}u^{1/2}.
\]
Its $L^2(\dstar)$ norm is at most
\[
 C\lambda^{5/2}Y_\lambda^2e^{-4\pi\lambda^2}U_\lambda^{1/2}
 \le C\lambda^{4s-1}\delta.
\]
These estimates cover the high-frequency portions of the aliases
$n<n_*$ as well as all the aliases $n\ge n_*$. Including the
cutoff-derivative term already estimated above yields
\[
 \|R'_\lambda\|
 \le C\lambda^{5/2}\delta^{1/2}Y_\lambda^{5/2}
          (Y_\lambda/\lambda)^{1/2}
      +C\lambda^{4s+1}\delta+C\lambda^3\delta^{1/2}
 \le C\lambda^2Y_\lambda^3\delta^{1/2}
 \le C\lambda^{11+6s}\delta^{1/2}.
\]
\end{proof}
Oscillatory radial asymptotics suggest a smaller derivative norm, but no such refinement is used here. The archimedean estimate below uses the separate polynomial upper bounds for $\|R_\lambda\|$ and $\|R'_\lambda\|$. These upper bounds alone do not imply a bound on their ratio.

\section{The energy $QW(r_\lambda,r_\lambda)$}\label{sec:energy}

\subsection{The bridge}

\begin{lem}[Lemma 5.2 of \cite{K}]\label{lem:bridge}
$QW(k_\lambda,k_\lambda)=QW(r_\lambda,r_\lambda)$.
\end{lem}
\begin{proof}
$K_\lambda\in\Rad(QW)$ by Theorem \ref{thm:repair}, and $K_\lambda,k_\lambda,r_\lambda\in\cC_b$ for every $b>0$ (they vanish for $u>\lambda$, and are double--exponentially small as $u\to0$ by (G4), (G5)), so all pairings are given by the absolutely convergent explicit formula. $QW(K_\lambda,k_\lambda)=0$ directly ($k_\lambda$ has compact support in $\R_+^*$), and $QW(K_\lambda,r_\lambda)=0$ by truncating $r_\lambda$ at $t=-T$ and letting $T\to\infty$ by dominated convergence (\cite{K}, \S5.1, (68)--(69)). Then $0=QW(K_\lambda,k_\lambda)=QW(k_\lambda,k_\lambda)+QW(r_\lambda,k_\lambda)$ and $0=QW(K_\lambda,r_\lambda)=QW(k_\lambda,r_\lambda)+QW(r_\lambda,r_\lambda)$; the form is real symmetric on real functions, so $QW(r_\lambda,k_\lambda)=QW(k_\lambda,r_\lambda)$ and the claim follows.
\end{proof}

Let $C_\lambda(v)=\int R_\lambda(t)R_\lambda(t+v)dt$ and $F_\lambda(e^v)=C_\lambda(v)$ as in \eqref{eq:corr}, so that $QW(r_\lambda,r_\lambda)=\Psi(F_\lambda)$. We estimate the three parts of \eqref{eq:Psi} separately; $\delta=\delta_4(\lambda)$.

\subsection{Correlation decay}

\begin{lem}\label{lem:corrdecay}
Put $\ell_\lambda:=\log(Y_\lambda/\lambda)+\eta_\lambda$. For every $v\ge0$,
\[
|C_\lambda(v)|\le\|R_\lambda\|\,
\|R_\lambda\mathbf 1_{t\le t_\lambda+\eta_\lambda-v}\|.
\]
Consequently,
\begin{equation}\label{eq:Cdecay}
\begin{aligned}
|C_\lambda(v)|&\le C\delta(\log\lambda)^2e^{-v/2}
&&(0\le v\le\ell_\lambda),\\
|C_\lambda(\ell_\lambda+\tau)|&\le
C\lambda^{s-6}\delta^{3/2}\log\lambda\,
e^{-2\pi\lambda^2(e^{\tau/s}-1)}&& (\tau\ge0).
\end{aligned}
\end{equation}
\end{lem}
\begin{proof}
The support condition $t+v\le t_\lambda+\eta_\lambda$ and Cauchy--Schwarz give the first inequality. For $0\le v\le\eta_\lambda$, use $|C_\lambda(v)|\le\|R_\lambda\|^2$ and Proposition \ref{prop:rL2}. For $\eta_\lambda\le v\le\ell_\lambda$, apply Corollary \ref{cor:tailnorm} with $\varsigma=v-\eta_\lambda$; the bounded factor $e^{\eta_\lambda/2}$ is absorbed into $C$. Finally, if $v=\ell_\lambda+\tau$, the threshold is $-\log Y_\lambda-\tau$, so the second bound follows from (G4) and Proposition \ref{prop:rL2}.
\end{proof}
The decay rate $\frac12$ is the borderline for the prime sum: this is why \cite{K} works with a rate $a>\frac12$, paid for by the weights of its Proposition 4.1. Here the transition to double-exponential decay at $v=\ell_\lambda$ replaces $a>\frac12$.

\subsection{The pole terms}

\begin{lem}\label{lem:pole}
$W_{0,2}(F_\lambda)=2I_+I_-$ with $I_\pm:=\int_\R R_\lambda(t)e^{\pm t/2}dt=\int_0^\infty r_\lambda(u)u^{\pm1/2}\dstar$, and
$$|I_-|\le C\lambda^{1/2}\delta^{1/2}(\log\lambda)^2,\qquad |I_+|\le C\lambda^{-1/2}\delta^{1/2}\log\lambda,\qquad |W_{0,2}(F_\lambda)|\le C\delta(\log\lambda)^3 .$$
\end{lem}
\begin{proof}
By \eqref{eq:W02} and \eqref{eq:corr}, $W_{0,2}(F_\lambda)=\int C_\lambda(s)(e^{s/2}+e^{-s/2})ds=2\int C_\lambda(s)e^{s/2}ds$ ($C_\lambda$ is even), and
$\int C_\lambda(s)e^{s/2}ds=\int\!\!\int R_\lambda(t)R_\lambda(t')e^{(t'-t)/2}dt\,dt'=I_-I_+$. Put $U:=\lambda^{-1}e^{\eta_\lambda}$ and $H_m:=\sum_{j=1}^m j^{-1}$, with $H_0:=0$. By \eqref{eq:aliasdec}, \eqref{eq:aliasnorm} and Tonelli's theorem for the non--negative majorants,
\begin{align*}
|I_-|&\le\sum_{n\ge1}\frac1n\int_{n/U}^\infty|\hat f_\lambda(y)|dy
=\int_{1/U}^\infty |\hat f_\lambda(y)|\,H_{\lfloor Uy\rfloor}\,dy,\\
|I_+|&\le\sum_{n\ge1}\int_{n/U}^\infty|\hat f_\lambda(y)|\frac{dy}{y}
=\int_{1/U}^\infty |\hat f_\lambda(y)|\frac{\lfloor Uy\rfloor}{y}\,dy
\le U\int_{1/U}^\infty |\hat f_\lambda(y)|dy .
\end{align*}
On $[1/U,Y_\lambda]$, $H_{\lfloor Uy\rfloor}\le C\log(2+UY_\lambda)\le C\log\lambda$. Proposition \ref{prop:fhat} gives
\[
\int_{1/U}^{Y_\lambda}|\hat f_\lambda(y)|dy
\le C\lambda^{1/2}\delta^{1/2}\big(1+\log(Y_\lambda/\lambda)\big)
\le C\lambda^{1/2}\delta^{1/2}\log\lambda .
\]
For the remaining weighted tail, use \eqref{eq:beyondY}. With $a=8\pi\lambda^2$ and $v=y/Y_\lambda$,
\begin{align*}
\int_{Y_\lambda}^\infty |\hat f_\lambda(y)|\log(2+Uy)dy
&\le C\lambda^{3/2}Y_\lambda e^{-a/2}
\int_1^\infty e^{-(a/2)v^{1/s}}\big(\log(2+UY_\lambda)+\log v\big)dv\\
&\le C\lambda^{3/2-2s}Y_\lambda e^{-4\pi\lambda^2}\log\lambda
\le C\lambda^{-3}\delta\log\lambda,
\end{align*}
where in the second line we used $\log v\le C_s v^{1/s}$ together with
$\int_0^\infty e^{-(a/2)v^{1/s}}dv=O_s(a^{-s})$ and
$\int_0^\infty v^{1/s}e^{-(a/2)v^{1/s}}dv=O_s(a^{-s-1})$. Thus
\[
|I_-|\le C\lambda^{1/2}\delta^{1/2}(\log\lambda)^2.
\]
The same unweighted integral estimate, together with (G1), gives
\[
\int_{1/U}^\infty|\hat f_\lambda(y)|dy\le C\lambda^{1/2}\delta^{1/2}\log\lambda,
\]
and $U\le2/\lambda$ for $\lambda$ large; hence
\[
|I_+|\le C\lambda^{-1/2}\delta^{1/2}\log\lambda.
\]
\end{proof}
(These absolute bounds ignore the oscillation of $\hat f_\lambda$ at frequency $\lambda$; oscillatory cancellation may yield smaller bounds for $I_\pm$.)

\subsection{The prime terms}

\begin{lem}\label{lem:primes}
$\sum_p|W_p(F_\lambda)|\le C\delta(\log\lambda)^3$.
\end{lem}
\begin{proof}
Put $N:=e^{\ell_\lambda}=e^{\eta_\lambda}Y_\lambda/\lambda$. By \eqref{eq:Wp} and the evenness of $C_\lambda$,
\[
W_p(F_\lambda)=2\log p\sum_{m\ge1}p^{-m/2}C_\lambda(m\log p).
\]
For $p^m\le N$, \eqref{eq:Cdecay} gives $p^{-m/2}|C_\lambda(m\log p)|\le C\delta(\log\lambda)^2p^{-m}$, hence
$$\sum_{p^m\le N}|{\rm term}|\le C\delta(\log\lambda)^2\sum_{n\le N}\frac{\Lambda(n)}{n}\le C\delta(\log\lambda)^2\big(\log N+O(1)\big)\le C\delta(\log\lambda)^3$$
by Mertens' theorem $\sum_{n\le N}\Lambda(n)/n=\log N+O(1)$ (and \eqref{eq:length}). For $n=p^m>N$, the second bound in \eqref{eq:Cdecay} with $e^{\tau/s}=(n/N)^{1/s}$ gives a contribution
\begin{align*}&\le C\lambda^{s-6}\delta^{3/2}\log\lambda\sum_{n>N}\frac{\log n}{n^{1/2}}e^{-2\pi\lambda^2((n/N)^{1/s}-1)}\\
&\le C\lambda^{s-6}\delta^{3/2}\log\lambda\cdot N^{1/2}\log N\int_1^\infty(1+\log v)v^{-1/2}e^{-2\pi(v^{1/s}-1)}dv\le C\lambda^{2s-5}\delta^{3/2}(\log\lambda)^2 ,\end{align*}
which is $\ll\delta$. Without the transition to faster decay the series $\sum\Lambda(n)/n$ would diverge: the rate $\frac12$ of Lemma \ref{lem:corrdecay} is the borderline case.
\end{proof}

\subsection{The archimedean term}

\begin{lem}\label{lem:arch}
$|W_\R(F_\lambda)|\le C\delta(\log\lambda)^3$.
\end{lem}
\begin{proof}
With $x=e^s$, $s>0$, \eqref{eq:WR} becomes
\begin{align*}W_\R(F_\lambda)&=(\log4\pi+\gamma_E)C_\lambda(0)+\int_0^\infty\frac{C_\lambda(s)e^{s/2}-C_\lambda(0)}{\sinh s}\,ds\\
&=C_\lambda(0)\Big[\log4\pi+\gamma_E+\kappa\Big]+\int_0^\infty\big(C_\lambda(s)-C_\lambda(0)\big)\frac{e^{s/2}}{\sinh s}ds ,\end{align*}
where $\kappa:=\int_0^\infty\frac{e^{s/2}-1}{\sinh s}ds<\infty$ (the integrand is $\to\frac12$ at $0$ and $\le2e^{-s/2}$ at $\infty$). Since $C_\lambda(0)=\|R_\lambda\|^2\le C\delta\log^2\lambda$, the first term is fine. For $s\ge1$, $\sinh s\ge e^s/4$. By Cauchy--Schwarz, $|C_\lambda(s)|\le C_\lambda(0)$, hence
$$\int_1^\infty\big(|C_\lambda(s)|+C_\lambda(0)\big)\frac{e^{s/2}}{\sinh s}ds
\le8C_\lambda(0)\int_1^\infty e^{-s/2}ds\le C\delta\log^2\lambda.$$
For $0<s\le1$ we use the exact identity, valid for real $R\in L^2(\R)$ with $R'\in L^2$, and the unitary translation group $U(s)$ of \eqref{eq:corr}:
\begin{equation}\label{eq:unitary}
C_\lambda(0)-C_\lambda(s)=\tfrac12\|U(s)R_\lambda-R_\lambda\|_2^2\le\min\Big\{2\|R_\lambda\|^2,\ \tfrac12s^2\|R'_\lambda\|^2\Big\}.
\end{equation}
Indeed $\|U(s)R-R\|^2=2\|R\|^2-2\langle U(s)R,R\rangle$ by unitarity; $\|U(s)R-R\|\le2\|R\|$; and $U(s)R-R=\int_0^sU(\sigma)R'\,d\sigma$ (Bochner integral, $R'=\frac{d}{dt}R$ the generator applied to $R$), whence $\|U(s)R-R\|\le s\|R'\|$. (In the spectral representation: $\|U(s)R-R\|^2=\int|e^{i\tau s}-1|^2|\hat R(\tau)|^2d\tau=\int4\sin^2(\tau s/2)|\hat R(\tau)|^2d\tau\le\min\{4\|R\|^2,s^2\|\tau\hat R\|^2\}$.) Since $e^{s/2}/\sinh s\le e^{1/2}/s$ on $(0,1]$, putting $s_0:=\min\{1,2\|R_\lambda\|/\|R'_\lambda\|\}$,
\[
\begin{aligned}
\int_0^1|C_\lambda(s)-C_\lambda(0)|\frac{e^{s/2}}{\sinh s}\,ds
&\le e^{1/2}\Big[\int_0^{s_0}\frac{s\|R'_\lambda\|^2}{2}\,ds
+\int_{s_0}^1\frac{2\|R_\lambda\|^2}{s}\,ds\Big]\\
&\le e^{1/2}\|R_\lambda\|^2
\Big[1+2\log^+\frac{\|R'_\lambda\|}{2\|R_\lambda\|}\Big].
\end{aligned}
\]
Finally, with $X:=C\delta^{1/2}\log\lambda\ge\|R_\lambda\|$ and $Z:=C\lambda^{P_s}\delta^{1/2}\ge\|R'_\lambda\|$ (Propositions \ref{prop:rL2}, \ref{prop:Rprime}): the function $x\mapsto x^2\log(Z/2x)$ is increasing on $(0,Ze^{-1/2}/2]$; if $\|R_\lambda\|\ge Ze^{-1/2}/2$ the bracket is $\le2$ and the bound is $\le2e^{1/2}X^2$; otherwise
\[
\begin{aligned}
\|R_\lambda\|^2\log\frac{Z}{2\|R_\lambda\|}
&\le \min(X,Ze^{-1/2}/2)^2
\log\frac{Z}{2\min(X,Ze^{-1/2}/2)}\\
&\le X^2(P_s\log\lambda+C).
\end{aligned}
\]
Hence the $(0,1]$ part is $\le C\delta(\log\lambda)^3$.
\end{proof}

\begin{rem}\label{rem:multiplier}
Inserting the spectral form of \eqref{eq:unitary} in the integral gives $\int_0^\infty(C_\lambda(s)-C_\lambda(0))\frac{e^{s/2}}{\sinh s}ds=-\int_\R|\hat R_\lambda(\tau)|^2m(\tau)d\tau$ with $m(\tau)=\int_0^\infty\frac{2\sin^2(\tau s/2)e^{s/2}}{\sinh s}ds\sim\log|\tau|$, using angular frequency for the unitary Fourier transform of $R_\lambda$. This is the Fourier multiplier form of the archimedean term in \cite{CCM} (digamma symbol). The estimate above combines $m(\tau)\lesssim\log(2+|\tau|)$ with the bounds on $\|R_\lambda\|$ and $\|R'_\lambda\|$; it does not require spectral localization. The oscillation of the prolate aliases suggests concentration at logarithmic frequencies of order $\lambda^2$, which would predict a contribution of order $\|R_\lambda\|^2\cdot2\log\lambda$. To deduce a lower bound of order $\|R_\lambda\|^2\log\lambda$, it would suffice to prove that a fixed positive proportion of the spectral mass lies at $|\tau|\ge c\lambda^2$ for some $c>0$. Such a lower concentration estimate is not established in Section \ref{sec:tail}; the claim that this logarithm is unavoidable for the present construction therefore remains conditional.
\end{rem}

\subsection{Conclusion}

\begin{prop}\label{prop:energy}
$|QW(r_\lambda,r_\lambda)|\le C\delta_4(\lambda)(\log\lambda)^3$.
\end{prop}
\begin{proof}
$|\Psi(F_\lambda)|\le|W_{0,2}(F_\lambda)|+|W_\R(F_\lambda)|+\sum_p|W_p(F_\lambda)|$ and Lemmas \ref{lem:pole}, \ref{lem:arch}, \ref{lem:primes}.
\end{proof}

\section{The main theorem}\label{sec:main}

\subsection{Comparison with the trial vector of \cite{CCM} and the lower bound on $\|k_\lambda\|$}

Let $k_\lambda^{CCM}:=\mathbf 1_{[\lambda^{-1},\lambda]}\cE(h_\lambda)$, with $h_\lambda$ extended by $0$ outside $[-\lambda,\lambda]$.

\begin{prop}\label{prop:CCM}
$\|k_\lambda-k_\lambda^{CCM}\|_{L^2(\dstar)}\le C\lambda^{-1}\delta^{1/2}\log\lambda$, and there is $c_0>0$ with $\|k_\lambda\|\ge c_0$ for $\lambda\ge\lambda_0$.
\end{prop}
\begin{proof}
On $[\lambda^{-1},\lambda]$, $k_\lambda-k_\lambda^{CCM}=\chi_\lambda\cE(f_\lambda)-\cE(h_\lambda)=\chi_\lambda\cE(d_\lambda)+(\chi_\lambda-1)\cE(h_\lambda)$, and $\cE(d_\lambda)=\cE((\theta_\lambda-1)h_\lambda)-c_{0,\lambda}\cE(\phi_0)-c_{1,\lambda}\cE(\phi_1)$.

\emph{Layer part.} $\cE((\theta_\lambda-1)h_\lambda)(u)=u^{1/2}\sum_n((\theta_\lambda-1)h_\lambda)(nu)$ and the summand vanishes unless $nu\in[\lambda-2w_\lambda,\lambda]$, i.e. $n\in[(\lambda-2w_\lambda)/u,\lambda/u]$, an interval of length $2w_\lambda/u\le2\lambda^{-2}<1$: at most one $n$ contributes, so $|\cE((\theta_\lambda-1)h_\lambda)(u)|\le u^{1/2}\sup_{L_\lambda}|h_\lambda|\le Cu^{1/2}\lambda^{1/2}\delta^{1/2}$, and the function is supported in $\Sigma:=\bigcup_{n\le\lambda^2}[(\lambda-2w_\lambda)/n,\lambda/n]$ with $\int_\Sigma u\,\dstar=\sum_{n\le\lambda^2}2w_\lambda/n\le2\lambda^{-3}(1+2\log\lambda)$. Hence its $L^2(\dstar)$ norm on the window is $\le C\lambda^{-1}\delta^{1/2}(\log\lambda)^{1/2}$.

\emph{Bumps.} $|\cE(\phi_i)(u)|\le u^{1/2}\#\{n:nu\le1\}\|\phi_i\|_\infty\le u^{-1/2}\|\phi_i\|_\infty$, and $\int_{\lambda^{-1}}^\lambda u^{-1}\dstar\le\lambda$, so $|c_{i,\lambda}|\|\cE(\phi_i)\|\le C\lambda^{-5/2}\delta^{1/2}\lambda^{1/2}=C\lambda^{-2}\delta^{1/2}$.

\emph{Strip part.} On $S_\lambda$, $\cE(h_\lambda)=K_\lambda-\cE(d_\lambda)$ with $|K_\lambda|\le C\lambda\delta^{1/2}$ (Proposition \ref{prop:rpoint}(ii)) and $|\cE(d_\lambda)|\le C\delta^{1/2}$ by the two previous items; the log--measure of $S_\lambda$ is $\lambda^{-4}$, so $\|(\chi_\lambda-1)\cE(h_\lambda)\|\le C\lambda\delta^{1/2}\lambda^{-2}=C\lambda^{-1}\delta^{1/2}$.

\emph{Lower bound.} By \cite{CCM}, Lemma 7.1, $\cE(h)\not\equiv0$ ($h$ the Hermite limit of $h_\lambda$; its Mellin transform is a non--zero multiple of Riemann's $\Xi$), so there is a compact $J\subset(0,\infty)$ with $\|\cE(h)\mathbf 1_J\|=:2c_0>0$. For $u\in J$, $|\cE(h_\lambda)(u)-\cE(h)(u)|\le u^{1/2}\big(\sum_{n\le\lambda/u}|h_\lambda(nu)-h(nu)|+\sum_{n>\lambda/u}|h(nu)|\big)\le u^{1/2}\big((\lambda/u)C\lambda^{-2}+\sum_{n>\lambda/u}|h(nu)|\big)\to0$ uniformly on $J$, by \cite{CCM}, Lemma 7.2 (7.8), and the Gaussian decay of $h$. For $\lambda$ large $J\subset[\lambda^{-1}e^{\eta_\lambda},\lambda]$, where $k_\lambda^{CCM}=\cE(h_\lambda)$, so $\|k_\lambda\|\ge\|\cE(h)\mathbf 1_J\|-\|(\cE(h_\lambda)-\cE(h))\mathbf 1_J\|-\|k_\lambda-k_\lambda^{CCM}\|\ge c_0$.
\end{proof}

\subsection{Statement}

\begin{thm}\label{thm:main}
Fix $s>1$. For $\lambda\ge\lambda_0(s)$ the vector $k_\lambda=\chi_\lambda\cE(f_\lambda)$ is smooth, supported in $[\lambda^{-1},\lambda]$, satisfies $\|k_\lambda\|\ge c_0>0$ and $\|k_\lambda-k_\lambda^{CCM}\|\le C\lambda^{-1}\delta_4(\lambda)^{1/2}\log\lambda$, and
\begin{equation}\label{eq:mainthm}
|QW_\lambda(k_\lambda,k_\lambda)|\le C_s\,\delta_4(\lambda)(\log\lambda)^3,\qquad \frac{|QW_\lambda(k_\lambda,k_\lambda)|}{\|k_\lambda\|^2_{L^2(\dstar)}}\le C_s'\,\delta_4(\lambda)(\log\lambda)^3 .
\end{equation}
In particular the lowest eigenvalue $\epsilon_\lambda$ of $QW_\lambda$ satisfies $\epsilon_\lambda\le C'_s\delta_4(\lambda)(\log\lambda)^3$.
\end{thm}
\begin{proof}
$QW_\lambda(k_\lambda,k_\lambda)=QW(k_\lambda,k_\lambda)=QW(r_\lambda,r_\lambda)$ by definition of $QW_\lambda$ and Lemma \ref{lem:bridge}; then Propositions \ref{prop:energy} and \ref{prop:CCM}.
\end{proof}

\subsection{Log--Fourier truncation}

We first record the interval version of the form-continuity estimate needed for the periodic projection.  Put
\[
 I_\lambda=[-\log\lambda,\log\lambda]
\]
and use the logarithm--exponential identification between $L^2([\lambda^{-1},\lambda],\dstar)$ and $L^2(I_\lambda,dt)$.

\begin{lem}[Interval $H^1$ continuity of the restricted Weil form]\label{lem:intervalH1}
For $\lambda$ sufficiently large, the form $QW_\lambda$ extends continuously to $H^1(I_\lambda)$ and
\begin{equation}\label{eq:intervalH1}
 |QW_\lambda(f,g)|\le C(1+\lambda\log\lambda)
 \|f\|_{H^1(I_\lambda)}\|g\|_{H^1(I_\lambda)} .
\end{equation}
No vanishing condition at the endpoints of $I_\lambda$ is required.
\end{lem}
\begin{proof}
It is enough first to prove the quadratic estimate for smooth functions on $I_\lambda$; the bilinear estimate then follows by polarization and rescaling.  Let $F$ be the zero extension to $\mathbb R$ of $f\in C^\infty(I_\lambda)$ and let
\[
 C_f(h):=\int_{\mathbb R}\overline{F(t)}F(t+h)\,dt .
\]
The restricted explicit formula of \cite{CCM}, Proposition 3.2 and (3.19)--(3.20), applies to such interval functions, without an endpoint vanishing condition.

For $0<h\le1$, split the translation difference into the overlap of $I_\lambda$ with $I_\lambda-h$ and the two endpoint strips.  Since $|I_\lambda|\ge1$, the one-dimensional Sobolev bound is uniform in $\lambda$: for any $t\in I_\lambda$, choose a unit subinterval $J\subset I_\lambda$ containing $t$ and a point $t_0\in J$ with $|f(t_0)|\le\|f\|_{L^2(J)}$; then the fundamental theorem of calculus and Cauchy--Schwarz give $|f(t)|^2\le2(\|f\|_{L^2(J)}^2+\|f'\|_{L^2(J)}^2)$.  Thus $\|f\|_\infty^2\le2\|f\|_{H^1(I_\lambda)}^2$, and therefore
\begin{equation}\label{eq:translationH1}
 \|F(\cdot+h)-F\|_2^2
 \le h^2\|f'\|_2^2+2h\|f\|_\infty^2
 \le Ch\|f\|_{H^1(I_\lambda)}^2 .
\end{equation}
Moreover
\[
 C_f(h)+C_f(-h)-2C_f(0)=-\|F(\cdot+h)-F\|_2^2 .
\]
In the logarithmic form of \eqref{eq:WR}, with $x=e^h$, the archimedean numerator can be written as
\[
 C_f(h)+C_f(-h)-2e^{-h/2}C_f(0)
 =\big(C_f(h)+C_f(-h)-2C_f(0)\big)
   +2(1-e^{-h/2})C_f(0).
\]
By \eqref{eq:translationH1} this is $O(h\|f\|_{H^1(I_\lambda)}^2)$ as $h\downarrow0$, while
$e^{h/2}/(e^h-e^{-h})=O(h^{-1})$.  For $h\ge1$, Cauchy--Schwarz gives
$|C_f(h)|\le\|f\|_2^2$ and the same kernel is $O(e^{-h/2})$.  Hence the full archimedean contribution is bounded by
\[
 C\|f\|_{H^1(I_\lambda)}^2 .
\]

For the pole term, Cauchy--Schwarz on $I_\lambda$ gives
\[
 \left|\int_{I_\lambda}f(t)e^{\pm t/2}\,dt\right|
 \le C\lambda^{1/2}\|f\|_2,
\]
so its absolute value is at most $C\lambda\|f\|_2^2$.  Finally, by \cite{CCM}, (3.20),
\[
 |\langle f,T(n)f\rangle|\le2n^{-1/2}\|f\|_2^2,
\]
and only $n\le\lambda^2$ occur.  Thus
\[
 \sum_{1<n\le\lambda^2}\Lambda(n)|\langle f,T(n)f\rangle|
 \le C\|f\|_2^2\sum_{n\le\lambda^2}\frac{\Lambda(n)}{\sqrt n}
 \le C\lambda\log\lambda\,\|f\|_2^2,
\]
where we used $\Lambda(n)\le\log(\lambda^2)$ and $\sum_{n\le\lambda^2}n^{-1/2}\le2\lambda$.
Combining the three terms proves the quadratic form of \eqref{eq:intervalH1}.

For general $f\in H^1(I_\lambda)$, approximate in $H^1(I_\lambda)$ by smooth interval functions.  The estimate just proved makes the approximating sequence Cauchy for the form norm (after adding a fixed lower-bound constant), and the closedness of $QW_\lambda$ (\cite{CCM}, Proposition 3.3) identifies the limit with the restricted Weil form.  Thus $H^1(I_\lambda)\subset\operatorname{Dom}(QW_\lambda)$ and \eqref{eq:intervalH1} follows by polarization.
\end{proof}

For the finite-dimensional truncation, let $P_N$ be the projection on the span of the $2N+1$ lowest periodic log--Fourier modes on $[\lambda^{-1},\lambda]$ (the space $E_N$ of \cite{CCM}, \S5.1) and $e_N=(I-P_N)k_\lambda$. The coefficient estimates of \cite{K}, (91)--(95), imply that for $N(\lambda)=\lceil D'_s\lambda^{4+2s}\log\lambda\rceil$ with $D'_s$ large one has $\|e_N\|_{H^1(I_\lambda)}\le C_M\lambda^{-M}\delta_4$ for any prescribed $M$, while $\|k_\lambda\|_{H^1(I_\lambda)}\le\lambda^{C}$.  Since $P_Nk_\lambda$ and $e_N$ are $H^1(I_\lambda)$ functions but need not vanish at the endpoints, Lemma \ref{lem:intervalH1} gives the required form bound. Hence
$$QW_{\lambda,N}(P_Nk_\lambda,P_Nk_\lambda)=QW_\lambda(k_\lambda,k_\lambda)-2QW_\lambda(k_\lambda,e_N)+QW_\lambda(e_N,e_N)=QW_\lambda(k_\lambda,k_\lambda)+O(\lambda^{C-M}\delta_4),$$
and $\|P_Nk_\lambda\|\ge c_0/2$: the finite--dimensional Rayleigh quotient is also $\le C\delta_4(\lambda)(\log\lambda)^3$, with $N(\lambda)=O(\lambda^8\log\lambda)$ for $s=2$. The exponent $4+2s$ arises in this construction as follows: the log--frequency scale of $k_\lambda$ at the upper end is $\lambda\cdot w_\lambda^{-1}=\lambda^4$ (since $u\partial_u\approx\lambda\partial_u$ at $u\approx\lambda$), and the Gevrey factor $\lambda^{2s}$ is the price of absorbing $\delta_4$, as in \eqref{eq:Y}.

\section{Remarks}\label{sec:remarks}

\begin{rem}[which logarithms are real]
The logarithmic losses in the proof have three sources: (a) the triangle inequality over the aliases in $\|r_\lambda\|$ (Proposition \ref{prop:rL2}), which contributes twice when the norm is squared; (b) the effective logarithmic length \eqref{eq:length}, in the prime sum and in the pole term; (c) the archimedean multiplier, Remark \ref{rem:multiplier}. Source (c) suggests an intrinsic loss: for a function with spectral mass concentrated at logarithmic frequency $\tau_0\gg1$, the $s$ integral in \eqref{eq:WR} produces $W_\R(F)\approx-\|R\|^2\log\tau_0$. If the lower concentration estimate described in Remark \ref{rem:multiplier} holds for $R_\lambda$, estimating the three parts of the explicit formula separately by their absolute values would incur a contribution of at least order $\|r_\lambda\|^2\log\lambda$. Under that additional hypothesis, going below this scale would require cancellation between the archimedean term and the other terms of the explicit formula, in particular the prime terms. We do not prove that lower concentration estimate here.
\end{rem}

\begin{rem}[the conjectured size of $\|r_\lambda\|^2$]\label{rem:zeta}
We expect the logarithm in Proposition \ref{prop:rL2} to be an artifact of the triangle inequality over the aliases, with no logarithmic enhancement in the lower tail. More precisely, with
\begin{equation}\label{eq:Cstar}
C_*:=\frac{16}{11\pi}\sum_{n\ge1}\frac{\arcsin(1/n)}{n}=1.0329309715\ldots ,
\end{equation}
we conjecture
\begin{equation}\label{eq:rtrue}
\|r_\lambda\|^2_{L^2(\dstar)}=\big(C_*+o(1)\big)\,\delta_4(\lambda)\qquad(\lambda\to\infty).
\end{equation}
We indicate the structure of a possible argument and leave its completion open, in particular the uniform estimates for the off-diagonal terms and their localized versions.

\emph{(a) Diagonal terms.} In the variable $y=1/u\ge\lambda$, the part of the tail norm below $u=\lambda^{-1}$ is $\int_\lambda^\infty|\sum_{n\ge1}\hat f_\lambda(ny)|^2dy$; the strip is treated separately. In parts (a) and (b), write $T_n$ for the hard-state alias $u^{-1/2}\hat h_\lambda(n/u)$ restricted to $0<u\le\lambda^{-1}$. By \eqref{eq:aliasnorm}, $\|T_n\|^2=\frac1n\int_{n\lambda}^\infty|\hat h_\lambda|^2=\frac\lambda n\int_n^\infty|\hat h_\lambda(\lambda x)|^2dx$. By \eqref{eq:continuation}, \eqref{eq:D65} and
$J_0(z)=\sqrt{2/(\pi z)}\big\{\cos(z-\tfrac\pi4)+O(z^{-1})\big\}$,
\[
\Big|\frac{\Ps_4(x;\gamma^2)}{\Ps_4(1;\gamma^2)}\Big|^2
=\frac{2}{\pi\gamma}\,\frac{\cos^2(\gamma\xi(x)-\pi/4)+o(1)}{x\sqrt{x^2-1}}
\qquad(x\ge2),
\]
with an additive remainder, uniform in this range. Averaging the oscillating half of $\cos^2$ gives a contribution $o(\gamma^{-1})$, and $\int_n^\infty\frac{dx}{x\sqrt{x^2-1}}=\arcsin\frac1n$. With $h_{4,\lambda}(\lambda)^2=4\pi\lambda\delta_4(1+o(1))$ (Proposition \ref{prop:endpoint}), $b_\lambda^2\to\frac8{11}$ and $\delta_0=O(\lambda^{-8}\delta_4)$, this gives, for fixed $n\ge2$, the asymptotic in
\begin{equation}\label{eq:Tn}
\|T_n\|^2=\Big(\frac{16}{11\pi n}\arcsin\frac1n+o(1)\Big)\delta_4(\lambda)\qquad(n\ \text{fixed}),\qquad \|T_n\|^2\le\frac{C\delta_4}{n^2}\quad(\text{all }n).
\end{equation}
For $n=1$, the exact leakage identity \eqref{eq:leak2} supplies the coefficient $\frac{16}{11\pi}\cdot\frac\pi2=\frac8{11}$. The majorant follows from Lemma \ref{lem:radial}, together with \eqref{eq:leak2} for $n=1$. Dominated convergence therefore gives $\sum_n\|T_n\|^2=(C_*+o(1))\delta_4$ for the hard-state diagonal sum. The factor $\arcsin(1/n)/n$ is of order $n^{-2}$, explaining the convergent diagonal series.

\emph{(b) Off-diagonal terms.} For $2\le a<k$, both $\hat h_\lambda(ay)$ and $\hat h_\lambda(ky)$ are oscillatory with frequencies of order $a\lambda,k\lambda$, and the phase difference satisfies $|k\xi'(kx)-a\xi'(ax)|\ge\frac12(k-a)$. This suggests an integration-by-parts estimate
\[
|\langle T_a,T_k\rangle|\le C\delta_4\lambda^{-1}
\Big[\frac1{ak(1+|a-k|)}+\frac1{ak\max(a,k)}\Big],
\]
whose right-hand side is summable over $2\le a<k$. The first row $B_a=\langle T_1,T_a\rangle$ is more delicate: $\hat h_\lambda(y)$ is not oscillatory near $y=\lambda$, and the difference phase $\gamma(\xi(ax)-\xi(x))$ has a non-degenerate stationary point at $x_{a,\lambda}=\sqrt{1+a^{-2}}+O(\gamma^{-1})$ for fixed $a$. Stationary phase suggests $B_a=O_a(\lambda^{-1}\delta_4)=o(\delta_4)$ for each fixed $a$, with the anticipated amplitude proportional to $a^{-2}$. To sum this over $a$, one would also need a uniform majorant such as $|B_a|\le C\delta_4a^{-2}$. A possible route is integration by parts against the phase of $\hat h_\lambda(ay)$, using the anticipated estimate $\int_\lambda^{2\lambda}|\hat h'_\lambda|\le C\lambda^{3/2}\delta_4^{1/2}$ (the endpoint layer contributes $O(\lambda^{1/2}\delta_4^{1/2})$, since $|\hat h'_\lambda|\le C\lambda^{7/2}\delta_4^{1/2}$ there and its width is $O(\lambda^{-3})$; beyond it one uses frequency times envelope). These estimates would imply $\sum_{a\ge2}|B_a|=o(\delta_4)$ by dominated convergence. Their proof requires uniform derivative control of the radial solution, which is not supplied by the displayed asymptotic formulas alone. The Liouville--Green (Jost) form of the exact equation \eqref{eq:ode}, with Olver-type error bounds, is a possible way to obtain it; that step remains to be completed.

\emph{(c) The Gevrey repair and the strip.} To transfer the proposed asymptotic from the hard state to $f_\lambda$, one must show that the repair and the strip do not change the leading constant. The triangle inequality for the truncated sum over $n<n_*$ gives only $O_s(\lambda^s\delta_4^{1/2})$. For the full series, the endpoint jumps of $d_\lambda$ prevent absolute summability of the individual $L^2$ norms. A more suitable route is Poisson summation for the even BV endpoint spike $L=(\theta_\lambda-1)h_\lambda$, which expresses its alias sum on $u\le\lambda^{-1}$ through the centered sampling $u^{1/2}\sum_nL(nu)-\tfrac12u^{-1/2}\hat L(0)$. The Fourier sums here must be interpreted in the BV sense, with the usual midpoint convention at jumps. For $2w_\lambda<u\le\lambda^{-1}$, at most one lattice point falls in the positive endpoint layer; the corresponding intervals are $[(\lambda-2w_\lambda)/n,\lambda/n]$, of length $2w_\lambda/n$. For $u<2w_\lambda$, the Riemann-sum error is bounded by $u\,{\rm TV}(L)\le Cu|h_\lambda(\lambda)|$. These observations suggest the estimate
\[
\int_0^{1/\lambda}\Big|u^{-1/2}\sum_{n\ge1}\hat L(n/u)\Big|^2\dstar
\le C|h_\lambda(\lambda)|^2w_\lambda(1+\log\lambda)
\le C\lambda^{-2}\delta_4\log\lambda.
\]
The corresponding expected bounds for the squared norms are $O(\lambda^{-5}\delta_4)$ for the bumps and $O(\lambda^{-1}\delta_4^2)$ for the term $\tfrac12u^{1/2}h_\lambda(0)$. The strip contributes $O(\lambda^{-2}\delta_4)$ by Proposition \ref{prop:rpoint}(ii). Completing the sampling estimates, together with the off-diagonal bounds in (b), would establish \eqref{eq:rtrue}.

\emph{(d) Possible consequences.} Applying the radial averaging argument to $n=1$, with separate control of the endpoint region, also suggests an independent derivation of
\[
\int_\lambda^\infty|\hat h_{4,\lambda}|^2
=\frac{h_{4,\lambda}(\lambda)^2}{4\pi\lambda}(1+o(1)).
\]
The Bessel layer $x-1\lesssim\gamma^{-2}$ contributes $O(\gamma^{-2})$ to the integral of the squared normalized radial solution. Controlling the remaining transition region would yield the displayed leading asymptotic; combined with the exact identity \eqref{eq:E1}, it would recover $h_{4,\lambda}(\lambda)^2=4\pi\lambda\delta_4(\lambda)(1+o(1))$, without differentiating Fuchs' expansion or using (4.37) of \cite{Du}. A quantitative relative remainder requires further uniform error estimates and is not asserted here.

If the arguments in (a)--(c) were completed, and if their localized versions established the corresponding bound $\|R_\lambda\mathbf 1_{t\le t_\lambda-v}\|^2\lesssim\delta_4e^{-v}$ in the range of Corollary \ref{cor:tailnorm}, Proposition \ref{prop:rL2} and that corollary would hold without the logarithm. The same energy argument would then bound both the archimedean term and the prime sum by $O(\delta_4\log\lambda)$. The pole term $2I_+I_-$ would still need a sharper estimate than the absolute-value bound of Lemma \ref{lem:pole}. For the hard-state tail without the multiplicative cutoff, the $n=1$ contribution to $I_-$ is $\frac12\int_{|y|>\lambda}\hat h_\lambda=O(\delta_4)$, by Fourier inversion and the defining two-mode constraint. The terms $n\ge2$ oscillate at frequency of order $\lambda$ with envelope $1/y$. This suggests using integration by parts to seek the estimates $I_-=O(\lambda^{-3/2}\delta_4^{1/2})$ and $I_+=O(\lambda^{-5/2}\delta_4^{1/2})$, including control of the repair and the multiplicative cutoff. Conditional on these localized correlation and pole-term estimates, one would obtain a final bound $C_s\delta_4(\lambda)\log\lambda$. None of these proposed improvements is used in Theorem \ref{thm:main}.
\end{rem}

\begin{rem}[numerical tests]
(a) Lemma \ref{lem:frob}: {\tt SpheroidalPSPrime[n,0,$\gamma$,z]/}\\{\tt SpheroidalPS[n,0,$\gamma$,z]} at $z\to1$ equals $\Lambda_n/2$ in the corresponding eigenvalue convention. (b) Proposition \ref{prop:endpoint}: $h_{n,\lambda}(\lambda)^2/(4\pi\lambda\delta_n(\lambda))\to1$. (c) To see the logarithms, plot $\epsilon_\lambda/\delta_4(\lambda)$, or the Rayleigh quotient of $k_\lambda^{CCM}$ divided by $\delta_4(\lambda)$, against $\log\lambda$: a $\log$--$\log$ plot as in \cite{CCM}, Figure 4, cannot distinguish $\delta_4$ from $\delta_4(\log\lambda)^k$ at $\lambda\le4$, but the ratio can.
\end{rem}
\section*{Declaration of Generative AI and AI-Assisted Technologies in Manuscript Preparation}

During the preparation of this work, the authors used AI for literature-search assistance, \LaTeX{} drafting, language editing, and assistance with checking the organization, notation, and internal consistency of the manuscript. After using this tool, the authors reviewed and edited the content as needed and take full responsibility for the content of the article.


\begin{thebibliography}{99}
\bibitem{Co-zeta} 
A.~Connes, 
\emph{Trace formula in noncommutative geometry and the zeros of the Riemann zeta function}, 
Selecta Math. (N.S.) 5 (1999), no.~1, 29--106.
\bibitem{CC} A. Connes, C. Consani, \emph{Spectral triples and $\zeta$--cycles}, Enseign. Math. (2023), arXiv:2106.01715; see also \emph{Weil positivity and trace formula, the archimedean place}, Selecta Math. 27 (2021).
\bibitem{CCM} A. Connes, C. Consani, H. Moscovici, \emph{Zeta spectral triples}, arXiv:2511.22755.
\bibitem{CZ} A. Connes, {The Riemann Hypothesis, past, present and a letter through time}, arXiv:2602.04022 [math.NT].
\bibitem{DLMF} NIST Digital Library of Mathematical Functions, \url{https://dlmf.nist.gov}, \S2.8(iv) (envelopes of Bessel functions), \S10.18.
\bibitem{Du} T. M. Dunster, \emph{Asymptotics of prolate spheroidal wave functions}, J. Classical Anal. 11 (2017), arXiv:1601.00699.
\bibitem{Fu} W. H. J. Fuchs, \emph{On the eigenvalues of an integral equation arising in the theory of band--limited signals}, J. Math. Anal. Appl. 9 (1964), 317--330.
\bibitem{Ho} L. H\"ormander, \emph{The Analysis of Linear Partial Differential Operators I}, Springer, 1983 (\S1.3--1.4: Denjoy--Carleman theorem, construction of cutoffs with prescribed derivative bounds).
\bibitem{K} D. Kastoris, \emph{Quantitative prolate approximants in the radical of the Weil quadratic form}, Zenodo (2026), \href{https://doi.org/10.5281/zenodo.22864295}{doi:10.5281/zenodo.22864295}.
\bibitem{MS} J. Meixner, F. W. Sch\"afke, \emph{Mathieusche Funktionen und Sph\"aroidfunktionen}, Springer, 1954 (Satz 9, p.\ 243, for the Hermite limit).
\bibitem{Ro} L. Rodino, \emph{Linear Partial Differential Operators in Gevrey Spaces}, World Scientific, 1993, Chapter 1.
\bibitem{Sl} D. Slepian, \emph{Some asymptotic expansions for prolate spheroidal wave functions}, J. Math. and Phys. 44 (1965), 99--140.
\end{thebibliography}
\end{document}